\documentclass[11pt,a4paper]{article}
\usepackage[margin=1in]{geometry}
\usepackage[T1]{fontenc}
\usepackage{lmodern}
\usepackage{amsmath,amsthm,mathtools,graphicx,booktabs,amssymb,float,mathrsfs}
\usepackage[hidelinks]{hyperref}
\usepackage[square,numbers,sort&compress]{natbib}
\theoremstyle{plain}
\newtheorem{theorem}{Theorem}[section]
\newtheorem{lemma}[theorem]{Lemma}

\newtheorem{corollary}[theorem]{Corollary}
\newtheorem{Assumption}{\bf Assumption}[section]

\theoremstyle{definition}

\newtheorem{definition}[theorem]{Definition}

\theoremstyle{remark}
\newtheorem{remark}[theorem]{Remark}
\title{A Necessary Stochastic Maximum Principle for Coupled
		Forward-Backward Stochastic Differential Equations
		with Semi-Markovian Switching}
\author{%
Hailing Dong\thanks{School of Mathematical Sciences,
Shenzhen University, P. R. China
(\email{hailing@szu.edu.cn}, \email{yuanzhuo@szu.edu.cn}).}
\and Yuanzhuo Song\footnotemark[2]
\and Chuoyuan Tang\thanks{%
  \raggedright
  School of Mathematical Sciences, Shenzhen University,
  P. R. China
  (\email{2650191002@mails.szu.edu.cn}).}
}
\date{December 11, 2026}
\providecommand{\email}[1]{\texttt{#1}}

\begin{document}
\maketitle
\begin{abstract}
This paper establishes a necessary stochastic maximum principle for coupled forward–backward stochastic differential equations with finite-state semi-Markov switching and a convex control domain. The switching process is constructed from a Markov renewal process with a general kernel, allowing dependence between the holding time and the next state conditional on the current state. New semimartingale decompositions of the semi-Markov process and its transition-counting processes are derived. A martingale representation theorem under the filtration jointly generated by the semi-Markov process and an independent Brownian motion is given by these compensated counting processes. This representation enables a standard formulation of backward stochastic differential equations in this filtration, for which well-posedness is established. These results provide the foundation for the variational analysis underlying the necessary stochastic maximum principle.
   
\end{abstract}
\section{Introduction}
Regime-switching models have attracted considerable attention in the study of stochastic systems \cite{EAM94,DH12,CSW22,GG09,SE26,D14}. A well-established theoretical framework uses finite-state continuous-time Markov chains to describe transitions between regimes. For example, Zhou and Yin~\cite{ZY03} incorporated Markov switching into continuous-time portfolio selection to capture regime-dependent market parameters. For further studies of stochastic systems with Markov switching, we refer the reader to \cite{EAM94,DH12,CSW22}. However, time-homogeneous Markov chains impose exponentially distributed holding times, limiting their ability to capture transitions that depend on the elapsed time in the current regime. This limitation is particularly relevant in applications where transition rates vary with the duration of a regime. For instance, in fault-tolerant control, component failure rates may exhibit a bathtub-shaped pattern, with higher failure risks during early operation and later deterioration \cite{HSZ14}. In reliability analysis, Kharoufeh et al.~\cite{KSU10} model the degradation of automotive protective coatings under changing weather conditions, with environmental holding times following Weibull, beta, and gamma distributions. Semi-Markov processes provide a suitable alternative by accommodating more general holding-time distributions and duration-dependent transitions, while retaining Markov chains as a special case. Their applications extend to financial markets \cite{FP15,GG09,SE26,D14}, queueing systems \cite{C69}, reliability analysis \cite{KSU10,MLD14,G15}, and fault-tolerant and networked control in engineering \cite{HSZ14,WM19}. These practical requirements and diverse applications highlight the need to incorporate semi-Markov switching into stochastic systems to describe regime changes more flexibly.

Explicit representations of semi-Markov processes in terms of stochastic differential equations are important for incorporating semi-Markov switching into stochastic systems. However, few studies have addressed this issue; the most notable and influential contributions are those of Ghosh and Goswami~\cite{GG09}, Elliott~\cite{E20}, and Goswami et al.~\cite{GSY24}. Ghosh and Goswami~\cite{GG09} construct a jump-diffusion with the same law as a semi-Markov process whose kernel has the product form \(P_{ij}(t)=p_{ij}F_i(t)\) and use this construction to model regime changes in stock price dynamics and study risk-minimizing option pricing. Goswami et al.~\cite{GSY24} extend this framework to a more general kernel \(Q_{ij}(y,n)\), which permits conditional dependence between the holding time and the next state and may also depend on the jump index \(n\). As in \cite{GG09}, they use a Poisson random measure to construct a jump-diffusion with the same distribution as the semi-Markov process under consideration. In a different formulation, Elliott~\cite{E20} directly derives the semimartingale representations of a finite-state continuous-time semi-Markov chain and its elapsed sojourn time and characterizes the generator of the augmented state–age process. However, the kernel used in this formulation has the same product form as that in \cite{GG09}. Building on these representations, Siu and Elliott~\cite{SE26} have recently derived an Itô formula for systems with semi-Markov switching. This formula enables them to obtain a semimartingale representation for option prices, which they then use to solve the pricing and hedging problem for European-style options under a semi-Markov-switching diffusion model.

The stochastic maximum principle extends Pontryagin’s principle for deterministic control problems to systems subject to random disturbances, providing necessary optimality conditions in terms of a Hamiltonian and associated adjoint equations. A foundational contribution is Peng’s general maximum principle for Brownian-driven systems with nonconvex control domains \cite{P90}. Forward–backward stochastic differential equations (FBSDEs) arise naturally in financial models that combine wealth or asset dynamics with recursive utility or contingent-claim valuation \cite{DE92,EPQ97}. Maximum principles for such systems have been extensively studied \cite{P93,Y10,HJX18}. In the presence of regime switching, these principles have been established for Markov-switching diffusions \cite{D11} and forward–backward systems, including models with jumps and partial information \cite{TW12,MP17}. Beyond the Markovian setting, the work of Deshpande~\cite{D14} is, to the best of our knowledge, the only existing study of stochastic maximum principles for forward systems with semi-Markov switching. Based on the construction in \cite{GG09}, the underlying filtration is generated by a Brownian motion and a Poisson random measure. The theoretical foundations and methods used to derive its maximum principle are therefore developed within the framework for systems with Poisson jumps. Furthermore, the jump-diffusion construction yields a process with the same law as the semi-Markov process. The corresponding optimality problem formulated directly under the filtration jointly generated by the semi-Markov process and an independent Brownian motion is not explicitly addressed.

Motivated by these theoretical gaps and practical needs, we establish a necessary stochastic maximum principle for coupled FBSDEs with semi-Markov switching and a convex control domain. Our framework allows a general semi-Markov kernel \(P_{ij}(t)\), relaxing the conditional independence assumption imposed in \cite{E20}. It is formulated directly under the filtration jointly generated by a Brownian motion and an independent semi-Markov process, in contrast to the Poisson random measure constructions used in \cite{GG09,GSY24,D14}. This filtration is more appropriate for our setting than that adopted in \cite{D14}. To facilitate the incorporation of semi-Markov switching into stochastic systems, we use the time-homogeneous Markov and Feller properties of the augmented process to derive semimartingale decompositions of the semi-Markov process and the counting processes \(V^j(t)\), \(j=1,\ldots,d\). The resulting compensated counting processes \(\widetilde V^j(t)\) allow us to express the martingale part of the semi-Markov process as a sum of stochastic integrals with respect to these processes, providing a more explicit characterization than that in \cite{E20}. Building on the construction of these compensated counting processes, we establish a martingale representation theorem under the joint filtration, expressing every square-integrable martingale as its initial value plus stochastic integrals with respect to the Brownian motion and the compensated counting processes \(\widetilde V^j(t)\). To the best of our knowledge, such an explicit martingale representation has not previously been developed under the natural filtration considered here. This representation enables us to formulate the corresponding BSDEs and, under appropriate assumptions, give the existence and uniqueness of their solutions and derive a priori estimates. These probabilistic and analytical results provide the foundation for the subsequent variational analysis and the necessary stochastic maximum principle.

The remainder of the paper is organized as follows. Section \ref{sec:semi-markov} develops the probabilistic framework for semi-Markov processes, including the time-homogeneous Markov and Feller properties of the augmented process, its generator, and the associated semimartingale representations. Section 3 establishes the martingale representation theorem and studies the well-posedness and a priori estimates of BSDEs under the resulting filtration. Finally, Section 4 derives a necessary stochastic maximum principle for coupled FBSDEs with semi-Markov switching over a convex control domain and provides an explicit example within the linear-quadratic framework.
\section{Semi-Markov Processes}
\label{sec:semi-markov}
Let \(E_0=\{1,\ldots,d\}\). The \(E_0\)-valued semi-Markov processes considered in this paper are constructed from Markov renewal processes whose transition laws are fully determined by the corresponding semi-Markov kernels \cite{LO01}. The definition of a semi-Markov kernel is given in Definition \ref{defkernel}

\begin{definition}[{\cite{KT65}}]\label{defkernel}
	Let \(\mathbf P(t)=(P_{ij}(t))_{i,j\in E_0}\) be a semi-Markov
	kernel, where each \(P_{ij}:[0,\infty)\to[0,1]\) is
	nondecreasing and right-continuous, with $P_{ij}(0)=0, P_{ii}(t)=0$ and $\sum_{j\in E_0}P_{ij}(\infty)=1,$ for all \(i,j\in E_0\) and \(t\ge0\), where \(P_{ij}(\infty):=\lim_{t\to\infty}P_{ij}(t)\). Write \(P_i(t)=\sum_{j\ne i}P_{ij}(t)\).
\end{definition}

 By \ref{defkernel}, instantaneous states and pseudo-jumps are excluded. We impose a regularity assumption on the semi-Markov kernel throughout to ensure well-posedness.

\begin{Assumption}\label{regularity}
	For any $(i,t) \in E_0 \times \mathbb{R}_{+}$, we assume strictly that $P_i(t) < 1$. For any distinct $i, j \in E_0$, $P_{ij}(t)$ is differentiable with respect to $t$ on $(0,\infty)$, yielding a Borel measurable derivative $p_{ij}(t) = \frac{\mathrm{d}}{\mathrm{d}t}P_{ij}(t)$.
\end{Assumption}

For distinct states $i, j \in E_0$ and the elapsed time $m$, we define the transition rate as $\lambda_{ij}(m) :=\dfrac{p_{ij}(m)}{1 - P_i(m)},  m \in (0,\infty).$ Furthermore, put $q_{i}(m) := \sum_{j \neq i} \lambda_{ij}(m),$ where \(p_i\) is the derivative of \(P_i\).

\begin{Assumption}\label{boundedtransitionrate}
	Each $\lambda_{ij}(\cdot)$ is a non-negative Borel measurable function on $\mathbb{R}_{+}$ bounded by a constant $c$. 
\end{Assumption}

Let $(\Omega, \mathscr{F})$ be a measurable space equipped with a probability transition kernel from $E_0 \times \mathbb{R}_+$ to $(\Omega, \mathscr{F})$ defined by $\mathbb{P}^{(i,m)} = \mathbb{P}((i,m), \cdot)$ for each $(i,m) \in E_0 \times \mathbb{R}_+$. Let $\{\alpha_t\}_{t\ge 0}$ be a semi-Markov process on $(\Omega, \mathscr{F})$ with state space $E_0$, as specified in Definition 2.4, satisfying $\mathbb{P}^{(i,m)}\{\alpha_0 = i,\, v_0 = m\} = 1$, where $v_0$ denotes the elapsed sojourn time in the initial state. Denote $\mu$ is the initial distribution of $(\alpha_0,v_0)$ and $\mathbb{P}(\cdot)=\int_{E_0\times \mathbb{R}_{+}} \mathbb{P}(y,\cdot) \mu (dy)$. \(\mathbb F=\{\mathscr F_t\}_{t\ge0}\) denotes the
completed natural filtration generated by the semi-Markov
process \(\alpha\), with the initial age \(v_0\) included:
\[
\mathscr F_t
=
\sigma\{\alpha_s:0\le s\le t\}
\vee \sigma\{v_0\}
\vee \sigma(\mathscr N),
\qquad t\ge0,
\]where \(\mathscr N\) is the collection of
\(\mathbb P\)-null sets and their subsets and augment it to be right-continuous. We then give the definition of Semi-Markov process under the completed filtered probability space $(\Omega, \mathscr F, \mathbb{F},\mathbb{P})$\cite{LO01}.
\begin{definition}\label{defSemi}
	Let \((T_n)_{n\ge0}\) be a sequence of stopping times satisfying
	\(T_0=-v_0\), \(T_n\le T_{n+1}\), and
	\(T_n<T_{n+1}\) on \(\{T_n<\infty\}\).
	Set \(T_\infty=\lim_{n\to\infty}T_n\) and
	\(X_n=T_n-T_{n-1}\) on \(\{T_{n-1}<\infty\}\) for \(n\ge1\). A \(E_0\)-valued process \(\alpha=\{\alpha_t\}_{t\ge0}\) is called a
	semi-Markov process with semi-Markov kernel \(\mathbf P\) if it is constant between successive jump times, $\alpha_t=\alpha_{T_n}$ on $\{T_n\le t<T_{n+1} \}$ and satisfies the following transition laws.
	For every \(n\ge1\), \(j\in E_0\), and \(t\ge s\ge0\), $\mathbb P
		\left(
		\alpha_{T_{n+1}}=j,\,
		T_{n+1}\le t
		\,\middle|\mathscr{F}_{T_n}
		\right)
		=
		P_{\alpha_{T_n}j}(t-T_n).$ The first jump satisfies $\mathbb P\left(\alpha_{T_1}=j,\, T_1\le t\,\middle|\mathscr{F}_{0} \right)=\frac{P_{\alpha_0,j}(v_0+t)-P_{\alpha_0,j}(v_0)}{1-P_{\alpha_0}(v_0)},$ for any $j\in E_0$ and $t\ge 0$.
\end{definition}
\begin{remark}\label{non-explosive_assumption}
	The function $P_{ij}(t)$ defines the probability that the semi-Markov process will spend a duration not longer than $t$ in the $i$-th state and then transition to the $j$-th state \cite{KT65}. Under our assumptions, the process is non-explosive; that is,
	\(\lim_{n\to\infty}T_n=\infty\), \(\mathbb P\)-a.s.
	Consequently, no specification of \(\alpha_\infty\) is needed
	to describe the process at finite times.
\end{remark}

By the definition and boundedness of the transition rate, fixing $\delta>0$, we have
\begin{equation}\label{eq:hazard_reexpress}
	\frac{P_i(m+\delta)-P_i(m)}{1-P_i(m)}
	=
	1-e^{-\int_0^\delta q_i(m+u)\,\mathrm du}
	\le 1-e^{-dc\delta}.
\end{equation}
Define \(A_n:=\bigcap_{k=n}^{\infty}\{X_k\le\delta\}\) for
\(n\ge1\).
Combining \eqref{eq:hazard_reexpress} with the Markov property of
\((\alpha_{T_n},X_n)_{n\ge0}\) yields
\(\mathbb P(A_n)\le(1-e^{-dc\delta})^n\), and hence $\sum_{n=1}^{\infty}\mathbb P(A_n)
\le e^{dc\delta}-1.$ The Borel--Cantelli lemma therefore gives
\(\mathbb P(\limsup_{n\to\infty}A_n)=0\),
which implies that $\mathbb P\left(\liminf_{n\to\infty}A_n\right)=0$ and \(\lim_{n\to\infty}T_n=\sum_{n=1}^{\infty}X_n=\infty\),
\(\mathbb P\)-a.s., which establishes the non-explosion
of the process.
Since \(\alpha\) is a non-explosive pure-jump process, its sample paths are c\`adl\`ag. 

To track the temporal dependency of the process, we introduce the supplementary elapsed time process $\{v_t \}_{t \ge 0}$, which is defined by
\begin{equation}\label{eq:vt_definition}
	v_t := \begin{cases}
		v_0 + t , & 0 \le t < T_1, \\
		t - \sup\{s \le t : \alpha_s \neq \alpha_t\},     & t \ge T_1.
	\end{cases}
\end{equation}
Trivially, $v_t$ denotes the elapsed time (or sojourn time) that has passed since the most recent state transition of $\alpha_t$ prior to or at time $t$. Furthermore, by \eqref{eq:vt_definition}, the elapsed time process $\{v_t\}_{t \ge 0}$ is $\mathbb{F}$-adapted. 

Although the semi-Markov process \(\{\alpha_t\}_{t\ge0}\) is generally not Markovian, the augmented process \(\{(\alpha_t,v_t)\}_{t\ge 0} \) is widely recognized as a time-homogeneous Markov process; see, for example, \cite[Theorem~3.12]{LO01}. However, a rigorous justification of this property is not provided in these accounts, and the strong Markov property is postulated without an explicit derivation of the transition semigroup. To address this gap and provide a rigorous foundation for our framework, Lemma~\ref{easytoshow} and Corollary~\ref{markov} establish the time-homogeneous Markov property and Feller property of the augmented process. These results provide the foundation for the subsequent derivation of a semimartingale decomposition of the semi-Markov process.
\subsection{Markov Property of the Augmented Semi-Markov Process}
Denote by $E = E_0\times\mathbb R_+$, which is locally compact, separable and metrizable, and we equip it with its Borel $\sigma$-algebra $\mathscr{B}(E)=2^{E_0}\otimes\mathscr{B}(\mathbb R_+)$.
Let \(B_b(E)\), \(C_b(E)\), and \(C_0(E)\) denote, respectively, the spaces of all bounded \(\mathscr{B}(E)\)-measurable functions on \(E\), of all bounded continuous functions on \(E\), and of all continuous real-valued functions on \(E\) vanishing at infinity.
Let \(\mathcal{P}(E)\) denote the collection of Borel probability measures on \((E,\mathscr{B}(E))\), endowed with the weak topology \(\sigma(\mathcal{P}(E),C_b(E))\); since \(E\) is a separable metrizable space, \cite[Theorem~15.12]{AB06} implies that \((\mathcal{P}(E),\sigma(\mathcal{P}(E),C_b(E)))\) is a separable metrizable space and comes equipped with Borel $\sigma$-algebra $\mathscr{B}(\mathcal{P}(E))$. The counting process \(N(t)\), which records the number of jumps
of \(\alpha\) in \((0,t]\), is almost surely finite for every
\(t\ge0\) by the non-explosion result in
Remark~\ref{non-explosive_assumption}.

Provided that $\mathbb{P}\{N(t)=n\} > 0$, let $P^*$ be the probability measure on the measurable space $(\Omega,\mathscr{F})$ defined by
\begin{align}\label{eq:Pstar}
	P^*(A) = \frac{1}{\mathbb{P}\{N(t)=n\}} \mathbb{P}\big( \{N(t)=n\} \cap A \big) \quad \text{for any } A \in \mathscr{F}.
\end{align}
\begin{lemma}\label{easytoshow}
	For any given $t$ and $s>0$, $\mathbb{P}\{X_{N(t)+1}\ge s+v_t|\mathscr{F}_t\}=\frac{1-P_{\alpha_t}(s+v_t)}{1-P_{\alpha_t}(v_t)}.$
\end{lemma}
\begin{proof}
	 First, let us consider the set $\{N(t)=n \}$. Let $P^{*}$ be another probability measure on the measurable space $(\Omega,\mathscr{F})$, defined by \eqref{eq:Pstar}. For any event $A \in \mathscr{F}_t$,
	\begin{align}\label{conclusion1}
		 \mathbb{P}\big\{ N(t)=n,\,X_{n+1} \ge s+v_t \mid \mathscr{F}_t \big\}=P^*\{ N(t)=n,\,X_{n+1} \ge s+v_t \mid \mathscr{F}_t \}.
	\end{align}
	Furthermore, we introduce an auxiliary probability space $\big( \{N(t)=n\}, \mathscr{F} \cap \{N(t)=n\}, \mathbb{P}^* \big)$, where for any event $A \in \mathscr{F} \cap \{N(t)=n\}$, $\mathbb{P}^*(A) := P^{*}(A).$ Define the embedding map $\kappa$:$\big( \{N(t)=n\}, \mathscr{F} \cap \{N(t)=n\}, \mathbb{P}^* \big)\to \big( \Omega, \mathscr{F}, \mathbb{P}^*\circ \kappa^{-1} \big)$ and $\mathbb{P}^*\circ \kappa^{-1}(A)=\mathbb{P}^*(A\cap \{N(t)=n\})=P^{*}(A)$ for any $A\in\mathscr{F}$ and $P^*\big\{ N(t)=n, \, X_{n+1} \ge s+v_t \big| \mathscr{F}_t \big\} = \mathbb{P}^*\circ \kappa^{-1}\big\{ N(t)=n, \, X_{n+1} \ge s+v_t\big| \mathscr{F}_t \big\}$ on $(\Omega,\mathscr F)$.
	This leads to
	\begin{align}\label{eq1}
		&P^{*}\{N(t)=n, X_{n+1}\ge s+v_t|\mathscr{F}_t\}\circ \kappa\nonumber\\
		&=1_{\{N(t)=n\}} \mathbb{P}^{*}\circ \kappa^{-1}\{N(t)=n,\, X_{n+1}\ge s+v_t|\mathscr{F}_t\}\nonumber\\
		&=1_{\{N(t)=n\}} \mathbb{E}^*\big[1_{\{X_{n+1}\ge s+t-T_n\}\cap \{N(t)=n\}} \big|\mathscr{F}_t\cap\{N(t)=n\}\big]\nonumber\\
		&=1_{\{N(t)=n\}}\mathbb{P}^*\{X_{n+1}\ge s+t-T_n,\, N(t)=n|\mathscr{F}_{T_n}\cap\{N(t)=n\}\}.
	\end{align}
	For any given $H:=H(v_0,\alpha_0,X_1,\alpha_1,\cdots,X_n,\alpha_n)$, we have
	\begin{align*}
		\mathbb{E}^{*}\left[H1_{\{X_{n+1}\ge s+t-T_n\}\cap\{N(t)=n\}} \right]&=\mathbb{E}^{*}\circ \kappa^{-1} \left[H1_{\{X_{n+1}\ge s+t-T_n\}\cap\{N(t)=n\}} \right]\\
		&=E^{*}\left[H1_{\{X_{n+1}>t-T_n\ge 0\}}1_{\{X_{n+1}\ge s+t-T_n\}} \right]\\
		&=E^{*}\left[H1_{\{T_n\le t \}}1_{\{X_{n+1}>t-T_n\}}\frac{1-P_{\alpha_n}(s+t-T_n)}{1-P_{\alpha_n}(t-T_n)}  \right]\\
		&=\mathbb{E}^{*}\left[H1_{\{N(t)=n\}}\frac{1-P_{\alpha_n}(s+t-T_n)}{1-P_{\alpha_n}(t-T_n)} \right]
	\end{align*}
	Combing this with \eqref{conclusion1} and \eqref{eq1} leads to 
	\begin{align}\label{eq:conditionalexpectation}
	\mathbb{P}\left\{X_{N(t)+1}\ge s+v_t,\,N(t)=n\big |\mathscr{F}_t \right\}&=P^{*}\{N(t)=n, X_{n+1}\ge s+v_t|\mathscr{F}_t\}\circ \kappa\notag\\
	&=1_{\{N(t)=n \}}\frac{1-P_{\alpha_n}(s+t-T_n)}{1-P_{\alpha_n}(t-T_n)}.	
	\end{align}
	and $\mathbb{P}\{X_{N(t)+1}\ge s+v_t|\mathscr{F}_t\}=\frac{1-P_{\alpha_t}(s+v_t)}{1-P_{\alpha_t}(v_t)}$. The proof is hence complete.\end{proof}

We proceed to prove that \((\alpha, v)\) is a time-homogeneous Markov process for any given initial data. Denote $\mathscr{G}_{n}^{\prime\prime} := \sigma\{\alpha_{T_k}, T_k, T_{k+1}; k \le n\}\vee \sigma (\mathscr{N})$. \cite[Corollary 2.1]{LO01} guarantees that $\{(\alpha_{T_n}, X_{n+1})\}_{n\in \mathbb{N}}$ is shown to be a Markov process with respect to the filtration $\mathscr{G}_{n}^{\prime\prime}$  and $N(t)$ is a $\mathscr{G}_{n}^{\prime\prime}$ stopping time. To obtain the existence and uniqueness of the semigroup associated with \((\alpha, v)\), we introduce the Markov transition and Markov operator on $E$ whose precise definitions are given below.
\begin{definition}\label{defMarkov_tran}~\cite{AB06}
	A map $P\colon E\to\mathcal{P}(E)$ is called a Markov transition if $P$ is Borel measurable. The Markov transition operator $\mathbf{P}$ induced by $P$ is defined by $\mathbf{P}f(x)=\int_{E}f(y)\,P(x,dy),$ for all $f\in B_b(E)$.
\end{definition}

Acroding to \cite{AB06}, a linear operator $\mathbf{P}$ on $B_b(E)$ is called a $\sigma$-order continuous Markov operator if $\mathbf{P} B_b(E)_{+}\subset B_b(E)_{+}$, $\mathbf{P}1_{E} = 1_{E}$ and  $\{\mathbf{P}f_n\}_{n\ge 1}$ decrease pointwise to $0$  whenever $\{f_n\}_{n\ge 1}\subset B_b(E)$ and decrease pointwise to $0$. By \cite[Theorem 9.6]{AB06}, every Markov operator is norm continuous. Moreover, Markov operators on $C_b(E)$ are defined in the same way as Markov operators on $B_b(E)$, except that the condition $\mathbf{P}B_b(E)\subset B_b(E)$ is replaced by $\mathbf{P}C_b(E)_{+}\subset C_b(E)_{+}$.

We first introduce a groups of Markov operators $\{\mathbf{Q}_{t}\}_{t\ge 0}$ on $B_b(E)$ defined by
\begin{align}
	\mathbf{Q}_tf(i,m)&=f(i,m+t)\frac{1-P_i(t+m)}{1-P_i(m)}+\sum_{k=1}^{\infty}\mathbf{Q}_t^kf(i,m)\label{tkjuti},
\end{align}
where $\mathbf{Q}^{1}_tf(i,m) :=
	\sum_{j=1}^{d}\int_{(0,t]} f(j,t-u)  [1-P_{j}(t-u)] \frac{p_{ij}(m+u)}{1-P_{i}(m)} du$ and $$\mathbf{Q}_t^nf(i,m):=\sum_{j=1}^{d}	\int_{(0,t]}\mathbf{Q}_{t-u}^{n-1}f(j,0)\frac{p_{ij}(m+u)}{1-P_i(m)}du$$ for any $(i,m)\in E$ and $n\ge 2$.
  \begin{corollary}\label{prestrongcontinuos}
 	For every $f \in C_b(E)$ and $(i,m) \in E$, we have $\lim_{t \downarrow 0} \mathbf{Q}_t f(i,m) = f(i,m)$ and the mapping $t \mapsto \mathbf{Q}_t f(i,m)$ is right-continuous.
 \end{corollary}
\begin{theorem}\label{markov1}
Under Assumptions~\ref{regularity} and \ref{boundedtransitionrate}, the joint process $(\alpha_t, v_t)_{t \ge 0}$ is a time-homogeneous Markov process with respect to the filtration $\mathbb{F}$. Furthermore, the Markov operators $\{\mathbf{Q}_t\}_{t\ge 0}$ on $B_b(E)$ satisfying $\mathbf{Q}_{t+s}f=\mathbf{Q}_{s}\mathbf{Q}_{t}f$ and 
\[ \mathbf{Q}_tf(\alpha_s, v_s)=\mathbb{E}_{\mathscr{F}_s}[f(\alpha_{t+s}, v_{t+s})] \]
for all $f\in B_b(E)$ and $s,t\in\mathbb{R}_+$. The explicit expression for $\mathbf{Q}_t$ is given by \eqref{tkjuti}.
\end{theorem}
\begin{proof}As established in Lemma \ref{easytoshow} and \cite[Theorem 3.12]{LO01}, the pair $(\alpha_t, v_t)_{t \ge 0}$ constitutes a time-homogeneous Markov process with respect to the filtration $(\mathscr{F}_t)_{t \ge 0}$. Then, we investigate their semigroup. Firstly, 
\begin{align*}
	&\mathbb{E}_{\mathscr{F}_s}\left[1_{\{N(t+s)=N(s)+1\}} f(\alpha_{t+s}, v_{t+s})\right]\\
	&=\sum_{i=1}^{d}\int_{(s,s+t]} f(i,t+s-u)  1_{\{T_{N(s)} \le s,\, v_s=s-T_{N(s)}\}}\\ &\qquad\mathbb{P}_{\mathscr{F}_s}\left\{ X_{N(s)+1}\in v_s-s+du,\, \alpha_{T_{N(s)+1}}=i,\,X_{N(s)+2}>t+s-u\right\}.
\end{align*}
It follows from \cite[Corollary 2.1 and Theorem 3.12]{LO01} and Lemma \ref{easytoshow} that
\begin{align}
	&\mathbb{P}_{\mathscr{F}_s}\big( X_{N(s)+1}\in v_s-s + du, \, \alpha_{T_{N(s)+1}} = i,  X_{N(s)+2}> t+s-u  \big) \nonumber \\
	&=\mathbb{E}_{\mathscr{F}_s} \Big[ \mathbb{E}_{\mathscr{G}''_{N(s)}} \big[ 1_{\{ X_{N(s)+1} \in v_s-s + du, \, \alpha_{T_{N(s)+1}} = i \}}
 1_{\{ X_{N(s)+2}> t+s-u \}}  \big] \Big] \nonumber \\
	&=\mathbb{E}_{\mathscr{F}_s}\left[1_{\{T_{N(s)+1} - T_{N(s)} \in v_s-s + du\}}\right] (1-P_{i}(t+s-u))\frac{p_{\alpha_{s},i}(v_s-s+u)}{p_{\alpha_{s}}(v_s-s+u)} \nonumber \\
	&= \frac{p_{\alpha_s, i}(v_s-s+u)}{1-P_{\alpha_s}(v_s)}[1-P_{i}(t+s-u)] \, du, \label{op1}
\end{align}
where \(p_{\alpha_{s}}(v_s-s+u)=0\) implies \(p_{\alpha_{s}i}(v_s-s+u)=0\), with the convention that \(0/0=0\).
Hence,
\begin{align*}
	&\mathbb{E}_{\mathscr{F}_s}\left[1_{\{N(t+s)=N(s)+1\}} f(\alpha_{t+s}, v_{t+s})\right]\\
	&=\sum_{i=1}^{d}\int_s^{s+t} f(i,t+s-u)  [1-P_{i}(t+s-u)] \frac{p_{\alpha_s, i}(v_s-s+u)}{1-P_{\alpha_s}(v_s)} du=\mathbf{Q}_t^{1}f(\alpha_s,v_s).
\end{align*}

 Similarly, we move on to the term $\mathbb{E}_{\mathscr{F}_s}\left[1_{\{N(t+s)=N(s)+2\}} f(\alpha_{t+s}, v_{t+s})\right]$. By \eqref{op1} and the tower property of conditional expectation, we have for any $s < u < z \le s+t$ and $i,j\in E_0$,
\begin{align*}
	&\mathbb{P}_{\mathscr{F}_s} \Big\{ T_{N(s)} \le s < T_{N(s)+1}, \, T_{N(s)+1} \in du, \, \alpha_{T_{N(s)+1}} \in i,\, T_{N(s)+2} \in dz, \nonumber\\
	&\qquad\quad \, \alpha_{T_{N(s)+2}} \in j, \, v_{s+t} = s+t-z \Big\} \nonumber \\
	&= \frac{p_{\alpha_s i}(v_s+u-s)}{1-P_{\alpha_s}(v_s)} p_{ij}(z-u)(1-P_{j}(s+t-z)) \,du\,dz
\end{align*}
and
\begin{align*}
	&\mathbb{E}_{\mathscr{F}_s}\left[1_{\{N(t+s)=N(s)+2\}} f(\alpha_{t+s}, v_{t+s})\right]\\
	&=\sum_{i=1}^{d}\int_s^{s+t}\frac{p_{\alpha_s i}(v_s+u-s)}{1-P_{\alpha_s}(v_s)}du\sum_{j=1}^{d}\int_u^{s+t}f(j,s+t-z)p_{ij}(z-u)(1-P_{j}(s+t-z))dz \\
	&=\sum_{i=1}^{d}\int_s^{s+t}\frac{p_{\alpha_s i}(v_s+u-s)}{1-P_{\alpha_s}(v_s)}\mathbf{Q}_{t+s-u}^{1}f(i,0)du =\sum_{i=1}^{d}\int_0^t\frac{p_{\alpha_s i}(v_s+u)}{1-P_{\alpha_s}(v_s)}\mathbf{Q}_{t-u}^{1}f(i,0)du.\qquad\qquad\qquad\qquad\qquad
\end{align*}
By induction, for any $m\ge 2$, $\mathbb{E}_{\mathscr{F}_{s} }\Big[1_{\{N(s+t)=N(s)+m\}} f(\alpha_{t+s}, v_{t+s})\Big]=\mathbf{Q}_{t}^mf(\alpha_s,v_s).$ Combing this with  Lemma \ref{easytoshow}, $\mathbb{E} \big[  f(\alpha_{t+s}, v_{t+s})| \mathscr{F}_{s} \big]=\mathbf{Q}_{t}f(\alpha_s, v_s)$
and $\mathbf{Q}_t$ is independent of $s$.

There, putting $s=0$ and $\mu=\delta_{(i,m)}$, $\mathbb{E}^{(i,m)} \big[  f(\alpha_{t}, v_{t}) \big]=\mathbf{Q}_{t}f(i, m)$. Combining this with $\mathbb{E} \big[  f(\alpha_{t+s}, v_{t+s})| \mathscr{F}_{s} \big]=\mathbf{Q}_{t}f(\alpha_s, v_s)$ yields
\begin{align}\label{timehomogeneousmarkov}
	\mathbb{E}\left[ f(\alpha_{t+s}, v_{s+t}) \Bigm| \mathscr{F}_s\right] = \mathbb{E}^{(\alpha_s, v_s)}\left[ f(\alpha_{t}, v_{t})\right]
\end{align}
and $(\alpha,v)$ is a time-homogeneous Markov process.

Finally, we verify the semigroup property, namely that $\mathbf{Q}_{t+s}=\mathbf{Q}_t\mathbf{Q}_s$ holds for all $s, t \in \mathbb{R}_{+}$. Given $f\in B_b(E)$ and $(i,m)\in E$,
\begin{align*}
	\mathbf{Q}_s \mathbf{Q}_t f(i,m) &= \mathbb{E}^{(i,m)} \Big[ \mathbf{Q}_tf(\alpha_{s}, v_{s}) \Big]=\mathbb{E}^{(i,m)} \Big[ \mathbb{E}^{(i,m)}\big[f(\alpha_{t+s}, v_{t+s})\bigm|\mathscr{F}_{s}  \big]  \Big]\\
	&=\mathbb{E}^{(i,m)} \Big[ f(\alpha_{t+s}, v_{t+s}) \Big]=\mathbf{Q}_{s+t}f(i,m).
\end{align*}
Fix $t\in \mathbb{R}_{+}$. By the bounded convergence theorem, $\mathbf{Q}_t$ is $\sigma$-order continuous.
\end{proof}

Theorem \ref{markov} show the existence and uniqueness of the semigroup for \((\alpha,v)\) using the adjoint operator of \(\{\mathbf{Q}_t\}_{t\ge 0}\) and show that  \(\mathbf{Q}_t\) is the Markov transition operator induced by \(Q_t\) from Definition \ref{defMarkov_tran}.

\begin{theorem}\label{markov}
	Under Assumption \ref{regularity} and \ref{boundedtransitionrate}, the joint process $(\alpha_t, v_t)_{t \ge 0}$ is a time-homogeneous Markov process with respect to the filtration $\mathbb{F}$, with transition semigroup $(Q_t)_{t\ge 0}$ defined by $Q_t(x):=\mathbf{Q}'_t\delta_{(x)}$ for any $t\in \mathbb{R}_{+}$, $x\in E$, where $\mathbf{Q}'_t$ is the adjoint operator of $\mathbf{Q}_t$.
\end{theorem}
\begin{proof}
	Theorem~\ref{markov1} shown that $\mathbf{Q}_t$ is a $\sigma$-continuous Markov opertor and by \cite[Theorem 19.9]{AB06}, the adjoint operator $\mathbf{Q}'_t$ maps $\mathcal{P}(E)$ to $\mathcal{P}(E)$, which implies that $\mathbf{Q}'_t\delta_{(i,m)}$ is a probability measure. Moreover, the duality identity yields given $f\in B_b(E)$,
	\begin{align*}
		\int_E f(x)\,Q_t(i,m,dx):=\langle f, Q_t(i,m) \rangle=\langle f, \mathbf{Q}_t'\delta_{(i,m)} \rangle=\langle \mathbf{Q}_t f, \delta_{(i,m)} \rangle=\mathbf{Q}_t f(i,m)
	\end{align*}
	and the mapping $Q_t\colon E\to \mathcal{P}(E)$ given by $(i,m)\mapsto Q_t(i,m)$ is the Markov transition generating $\mathbf{Q}_t$. Since $\mathbf{Q}_t(B_b(E))\subset B_b(E)$, $Q_t$ is Borel measurable by \cite[Theorem 19.7]{AB06}.

	Consider the mapping \(Q:\mathbb{R}_{+}\times E \to \mathcal{P}(E)\) defined as \(Q(t,x)=Q_t(x)\). For any $x\in E$, let $G \colon \mathbb{R}_{+}\to \mathcal{P}(E)$ be the mapping defined by $G(t)=Q_t(x)$ and the corresponding operator $\mathbf G:B_b(E)\to \mathbb{R}^{\mathbb{R}_{+}}$.  By Theorem~\ref{prestrongcontinuos}, it then follows that $\mathbf Gf$ is right-continuous for all $f\in C_b(E)$. Combining this with the fact that $Q_t$ is Borel measurable follows that $(t,x) \mapsto  \langle f, Q_t(x) \rangle $ is $\mathscr{B}(\mathbb{R}_{+}) \otimes \mathscr{B}(E)$-measurable, which leads to $Q$ is Borel measurable.
	
	Employing the property that indicator functions of open subsets of $E$ can be approximated pointwise by functions in $C_b(E)$, the bounded convergence theorem yields that for every open set $A\subset E$, $(t,x)\to Q_t(x,A)$ is $\mathscr{B}(\mathbb{R}_{+})\otimes \mathscr{B}(E)$ measurable. Consequently, the Monotone Class Theorem guarantees that $(t,x)\to Q_t(x,A)$ is $\mathscr{B}(\mathbb{R}_{+})\otimes \mathscr{B}(E)$ measurable for any $A\in \mathscr{B}(E)$.
	
	Finally, we show that the family of transition probability kernels $\{Q_t\}_{t\ge 0}$ satisfies the Chapman–Kolmogorov identity. It follows from the duality identity that for any $A\in\mathscr{B}(E)$,
	\begin{align*}
		Q_{t+s}(x,A)=\langle 1_A, \mathbf{Q}_{t+s}'\delta_{x} \rangle	=\langle \mathbf{Q}_{t+s} 1_A, \delta_{x} \rangle=\langle \mathbf{Q}_{t}\mathbf{Q}_{s} 1_A, \delta_{x} \rangle=\langle \mathbf{Q}_{s} 1_A, \mathbf{Q}_t'\delta_{x} \rangle
	\end{align*}
	and
	\begin{align}\label{ck}
		Q_{t+s}(x,A)=\int_E\mathbf{Q}_s1_A(y)Q_t(x,dy)=\int_EQ_t(x,dy)Q_s(y,A).
	\end{align}	
\end{proof}
\subsection{Feller Property of the Augmented Semi-Markov Process}The operators $(\mathbf Q_t)_{t\geq 0}$ defined in
Theorem~\ref{markov} need not map $C_0(E)$ into itself, so their Feller property on $E$ does not follow directly. To address this, we impose an additional regularity assumption on the semi-Markov transition kernel, namely, $P_{ij}$is continuously differentiable on \((0,\infty)\) for every $i,j\in E_0$. We then compactify the state space $E$, extend the transition
operators to the compactified space, and examine the resulting semigroup. After verifying the hypotheses of
\cite[Theorem~19.41]{AB06}, we establish the Feller property of the extended semigroup and characterize its infinitesimal
generator.

\begin{Assumption}\label{op_continuous}
	Suppose that \(P_{ij}\) is continuously differentiable on \((0,\infty)\) for any $i,j\in E_0$. 
\end{Assumption}
\begin{Assumption}\label{transitionrateinfinity}
	For every pair of distinct states $i,j\in E_0$, $\lim_{m\to\infty}\lambda_{ij}(m)$ exists. We denote this limit by $\lambda_{ij}(\infty)$,
	thereby extending the function $\lambda_{ij}$ defined in
	Assumption~\ref{boundedtransitionrate} from $(0,\infty)$
	to $(0,\infty]$.
\end{Assumption}

Let \(\bar{E} = E \cup \{(1,\infty), (2,\infty), \dots, (d,\infty)\}\) be a metrizable compactification of \(E\) obtained by adding \(d\) points at infinity and equip it with the augmented $\sigma$-algebra $$\mathscr{B}(E) \bigvee \sigma\{(1,\infty), (2,\infty), \dots, (d,\infty)\},$$ which coincides with the $\mathscr{B}(\bar{E})$. To formulate this concisely and precisely, let $\partial E \coloneqq \{ (i, \infty) \mid i \in E_0 \}$ denote the boundary state space.  Any real-valued function \(f\) on \(E\) can be regarded as a
function on \(\bar E\) by setting \(f=0\) on \(\partial E\).
For every \(f\in C(\bar E)\), the restriction \(f|_E\) belongs
to \(C_b(E)\).
For such \(f\), we abbreviate \(\mathbf Q_t(f|_E)\) as
\(\mathbf Q_t f\) without loss of generality.

\begin{lemma}\label{Cb2Cb}
	Under the Assumption \ref{regularity}, \ref{boundedtransitionrate} and \ref{op_continuous},  $\mathbf{Q}_t(C_b(E)) \subset C_b(E)$ for any $t\in \mathbb{R}_{+}$.
\end{lemma}
\begin{proof}
	For any \(f \in C_b(E)\), let \(M\) be an upper bound of \(f\). Integrating by parts and induction yield $\mathbf{Q}_t^{n}|f|(j,0)\le M(\max_{i\in E_0}P_i(t))^n$ and
	\begin{align}\notag
		\sum_{k=2}^{\infty}\sum_{j=1}^{d}	\int_{(0,t]}\mathbf{Q}_{t-u}^{k-1}|f|(j,0)du\le dMt\max_i\frac{P_i(t)}{1-P_i(t)},
	\end{align}
	where the series of functions on the right-hand side converges uniformly with respect to \(m\).
	Combing this with \eqref{tkjuti} gains $|\mathbf{Q}_tf(i,m)|\le C_{d,t,M}+cdMt\max_i\frac{P_i(t)}{1-P_i(t)}$ for any \((i,m) \in E\). Furthermore, by the dominated convergence theorem, the general term of \(\mathbf{Q}_t f(i,m)\) is continuous in \(m\); hence \(\mathbf{Q}_t f\in C_b(E)\).
\end{proof}
\begin{theorem}\label{extended_op_markov}
	Under Assumption~\ref{regularity},  \ref{boundedtransitionrate}, \ref{op_continuous} and \ref{transitionrateinfinity}, for any $t\in\mathbb{R}_{+}$ we define the extension \(\bar{\mathbf{Q}}_t\) of \(\mathbf{Q}_t\) as follows: for every \(f \in C(\bar{E})\), the function \(\bar{\mathbf{Q}}_t f\) agrees with \(\mathbf{Q}_t f\) on \(E\), and
	\begin{align}\label{eq:key_limit}
		\bar{\mathbf{Q}}_t f(i,\infty) = \lim_{m\to\infty}\mathbf{Q}_t f(i,m)
	\end{align}
	 for all \(i \in E_0\).
	Then \(\bar{\mathbf{Q}}_t\) maps \(C(\bar{E})\) into \(C(\bar{E})\) and is a Markov operator satisfying $\bar{\mathbf{Q}}_t\bar{\mathbf{Q}}_s=\bar{\mathbf{Q}}_{t+s}$ on \(C(\bar{E})\).
\end{theorem}
\begin{proof}
	\textit{Step 1.} We first establish the well‑definedness of \eqref{eq:key_limit}.
	Similar to the derivation in Lemma \ref{Cb2Cb}, interchangeability of series summation and the limit is guaranteed, whence it follows that for the given $f\in C(\bar{E})$ and $t>0$
    \begingroup
    \setlength{\jot}{-5pt}
	\begin{align}\label{eq:barQtf-infty}
		&\lim_{m \to \infty} \mathbf{Q}_t f(i,m)\notag \\
        &= f(i,\infty)e^{-q_i(\infty)t} + \sum_{j=1}^{d}\int_{(0,t]} f(j,t-u)(1-P_{j}(t-u)) e^{-q_i(\infty)u}\lambda_{ij}(\infty)\,du \nonumber\\
		& + \sum_{k=2}^{\infty}\sum_{j=1}^{d} \int_{(0,t]} \mathbf{Q}_{t-u}^{k-1}f(j,0) e^{-q_i(\infty)u}\lambda_{ij}(\infty) \,du
	\end{align}
    \endgroup
	where the limit is passed inside the integrals by virtue of the Dominated Convergence Theorem.

	\textit{Step 2.} Next, prove that $\bar{\mathbf{Q}}_t(C(\bar{E}))\subset C(\bar{E})$ is a Markov operator. Owing to the fact that the restriction of $f$ to $E$ belongs to $C(E)$, $\bar{\mathbf{Q}}_t f\big|_E=\mathbf{Q}_t f\in C_b(E)$ by Lemma \ref{Cb2Cb}. It follows from \eqref{eq:key_limit} that \(\bar{\mathbf{Q}}_t f(i,\infty) = \lim_{m\to\infty}\mathbf{Q}_t f(i,m)=\lim_{m\to\infty}\mathbf{\bar{Q}}_t f(i,m)\) for all \(i \in E_0\). It is trivial to verify that $\bar{\mathbf{Q}}_t f$ is non‑negative whenever $f$ is non‑negative and that $\bar{\mathbf{Q}}_t 1= 1$. These two facts together imply that $\bar{\mathbf{Q}}_t$ is a Markov operator.
	
	 Furthermore, \eqref{eq:key_limit} implies that for every $f\in C(\bar{E})$ and $i\in E_0$,
     \begingroup
    \setlength{\jot}{-5pt}
	\begin{align*}
		\bar{\mathbf{Q}}_t\bar{\mathbf{Q}}_sf(i,\infty) &= \lim_{m\to\infty} \mathbf{Q}_t\bar{\mathbf{Q}}_sf(i,m)
		=\lim_{m\to\infty}\int_{E} \bar{\mathbf{Q}}_sf(y)Q_t(i,m,dy)\\
		&=\lim_{m\to\infty}\int_{E} \mathbf{Q}_sf(y)Q_t(i,m,dy)=\lim_{m\to\infty}\mathbf{Q}_{t+s}f(i,m)=\bar{\mathbf{Q}}_{t+s}f(i,\infty).
	\end{align*}
    \endgroup
	Together this with Theorem~\ref{markov1} implying that $\bar{\mathbf{Q}}_t\bar{\mathbf{Q}}_sf = \bar{\mathbf{Q}}_{t+s}f$ for any $f \in C(\bar{E})$. 
\end{proof}

\begin{remark}
	Examples of holding-time distributions with these properties include gamma distributions with shape parameter at least one and a positive rate parameter, lognormal distributions, and Lomax distributions with positive shape and scale parameters. Such distributions have applications in queueing theory, engineering, and reliability analysis; see, for example, \cite{C69,KSU10,G15}.
\end{remark}

\begin{corollary}\label{strongcontinuous}
	Under the conditions of Theorem~\ref{extended_op_markov},  $\lim_{t\to 0^+}\|\bar{\mathbf{Q}}_tf-f\|=0$ for any $f\in C(\bar{E})$.
\end{corollary}
\begin{proof}
	Similar to the estimates in Corollary \ref{prestrongcontinuos}, one derives $\lim_{t\to 0+}\bar{\mathbf{Q}}_t f(x)=f(x)$ for all $x\in \bar{E}$. According to \cite{GF16}, this yields $\lim\limits_{t\to 0+}\|\bar{\mathbf{Q}}_t f-f\|=0$ for any $f\in C(\bar{E})$.
\end{proof}

Since $\bar{E}$ is a compact metrizable space, the Riesz
representation theorem identifies the norm dual of
$C(\bar{E})$ with the space of finite signed regular Borel
measures on $\bar{E}$, equipped with the total variation norm.
Under the assumptions of Theorem~\ref{extended_op_markov},
$\bar{\mathbf{Q}}_t$ is a Markov operator on $C(\bar{E})$
for every $t\geq 0$. Hence, by \cite[Theorem~19.2]{AB06},
 $\bar{\mathbf{Q}}_t'\mathcal{P}(\bar{E})
\subseteq \mathcal{P}(\bar{E}).$
Proceeding as in the proof of Theorem~\ref{markov},
we combine the duality identity
with \cite[Theorem~19.41]{AB06} to obtain a continuous
Markov transition $\bar{Q}_t$ on $\bar{E}$ satisfying $\bar{Q}_t(x,\cdot)
=\bar{\mathbf{Q}}_t'\delta_x,$ for any $x\in\bar{E}$ and associated transition operator agrees with
$\bar{\mathbf{Q}}_t$. Then, we extend $\bar{\mathbf{Q}}_t$
to $B_b(\bar{E})$ and by \cite[Theorem~19.7]{AB06}, this extension satisfies $\bar{\mathbf{Q}}_t B_b(\bar{E})
\subseteq B_b(\bar{E}).$
Combining these observations with
Theorem~\ref{extended_op_markov} and
Corollary~\ref{strongcontinuous}, we obtain the following theorem by the same argument in Theorem \ref{markov}.

\begin{theorem}\label{thm:feller}
	Under the condition of Theorem \ref{extended_op_markov}, the collection $(\bar{Q}_t)_{t \ge 0}$ of transition kernels defined by $\bar{\mathbf{Q}}_t'\delta_{x}$ for any $x\in \bar{E}$ forms a Feller semigroup on $\bar{E}$. 
\end{theorem}

For notational simplicity, in the remainder of this paper, we shall denote the extended semigroup $\{ \bar{Q}_t\}_{t\ge 0}$ simply by $\{ Q_t\}_{t\ge 0}$.
Under additional assumptions, Theorem~\ref{thm:generator} shows that certain sufficiently regular functions belong to the domain of the infinitesimal generator of the Feller semigroup \((Q_t)_{t\geq 0}\) established in Theorem~\ref{thm:feller}, and gives a formula for the generator on this class.

\begin{theorem}\label{thm:generator}
Let \(L\) denote the infinitesimal generator of the Feller semigroup
\((Q_t)_{t\ge0}\) established in Theorem~\ref{thm:feller}.
Assume further that \(\lim_{t\downarrow0}\lambda_{ij}(t)\) exists
for every \(i,j\in E_0\), and define
\(\lambda_{ij}(0):=\lim_{t\downarrow0}\lambda_{ij}(t)\).
If \(\psi\in C(\bar E)\) is continuously differentiable with
respect to its second variable and the corresponding partial
derivative vanishes at infinity, then \(\psi\) belongs to the
domain \(\mathcal D(L)\) of \(L\).
Moreover, \(L\psi\) is given explicitly by
\begin{equation}\label{generator}
	L\psi(i,m) = \sum_{j \neq i} \lambda_{ij}(m) \big[ \psi(j,0) - \psi(i,m) \big] + \frac{\partial \psi}{\partial m}(i,m), \quad \forall\, (i,m) \in \bar{E}.
\end{equation}
\end{theorem}
\begin{proof}
    A simple calculation shows that for any state $(i,m) \in E_{0}\times \overline{\mathbb{R}}_{+}$, 
	\begin{equation*}
		\lim_{t \to 0} \frac{Q_t \psi(i,m) - \psi(i,m)}{t} = \sum_{j\neq i}\lambda_{ij}(m)[\psi(j,0)-\psi(i,m)]+\psi_{t}(i,m).
	\end{equation*}
    and $L\psi \in C(\bar{E})$. Then \cite[Theorem 1.33]{BSW14} yields the conclusion we want.
\end{proof}

Finally, we conclude this section with a concrete example of a semi-Markov process satisfying the assumptions of Theorem~\ref{thm:generator}. Let \(E_0=\{1,2,3\}\), \(\alpha_0=1\), and \(v_0=0\). Define the nonzero
transition rates, for \(v\geq0\), by
\[
\begin{aligned}
	\lambda_{12}(v)&=0.5+0.49e^{-v},
	&\lambda_{13}(v)&=0.5-0.49e^{-v},\\
	\lambda_{21}(v)&=0.02+\frac{0.01}{1+v},
	&\lambda_{23}(v)&=0.03+0.01e^{-v},\\
	\lambda_{31}(v)&=0.04+0.02ve^{-v},
	&\lambda_{32}(v)&=0.02+\frac{0.01}{(1+v)^2}.
\end{aligned}
\]
Set \(q_i(v)=0\). Each rate is strictly positive,
bounded, continuously differentiable, and has a finite limit
as \(v\to\infty\). Writing
\(P_i(v)=1-\exp\{-\int_0^v\sum_{j\ne i}\lambda_{ij}(s)\,\mathrm ds\}\),
we obtain $P_1(v)=1-e^{-v}$,
\[
\begin{aligned}
	P_2(v)&=1-\exp\!\left[
	-0.05v-0.01\log(1+v)-0.01(1-e^{-v})
	\right],\\
	P_3(v)&=1-\exp\!\left[
	-0.06v-0.02\bigl(1-(1+v)e^{-v}\bigr)
	-\frac{0.01v}{1+v}
	\right].
\end{aligned}
\]
The corresponding semi-Markov kernel is specified by
\[
P_{ij}(t)=\int_0^t (1-P_i(v))\lambda_{ij}(v)\,\mathrm dv
\quad (i\ne j),
\qquad P_{ii}(t)=0.
\]
Hence the holding time and the next state are conditionally
dependent, and the kernel cannot be factored as
\(P_{ij}(t)=p_{ij}F_i(t)\).

\subsection{Semimartingale decompositions for semi-Markov processes and martingale representation theorem}In this section, using the Feller property of $(\alpha,v)$, we derive the special semimartingale decompositions and predictable dual projections of $V^j$; see \eqref{numberj}. Theorem~\ref{martinglerepresentthm4semimarkov} establishes square-integrable martingale representation under the semi-Markov filtration $\mathbb F$. This section lays the groundwork for both martingale representation and BSDE theory under the filtration jointly generated by the semi-Markov process and an independent Brownian motion.

Let $f^{i}(\alpha_t, v_t)=1_{\{i\}} (\alpha_t)\in \mathscr{F}_t$. From Theorem~\ref{thm:generator} and Theorem 6.14 in \cite{GF16}, we can get the semimartingale decomposition of $\{f^{i}(\alpha_t)\}_{t\geq 0}$,
\begingroup
\setlength{\jot}{0pt}
\begin{equation}\label{f^i}
	\begin{split}
		f^{i}(\alpha_t)
		&= f^{i}(\alpha_0) + \int_{(0,t]} \sum_{j \neq \alpha_s} \lambda_{\alpha_s j}(v_s) \left[ 1_{\{i\}}(j) - 1_{\{i\}}(\alpha_s) \right] \,\mathrm{d}s + M^{i}_t \\
		&= f^{i}(\alpha_0) + \int_{(0,t]} \lambda_{\alpha_s i}(v_s) \left( 1 - 1_{\{i\}}(\alpha_s) \right) - \sum_{j\neq i}\lambda_{ij}(v_s)1_{\{i\}}(\alpha_s)\,\mathrm{d}s + M^{i}_t,
	\end{split}
\end{equation}
\endgroup
where $\{M^{i}_{t}\}_{t \ge 0}$ is a square-integrable martingale of finite variation. Since only a finite number of jumps occur within any finite time interval, the quadratic variation satisfies $[M^{i}, M^{i}]_t = [f^{i}(\alpha), f^{i}(\alpha)]_t = \sum_{0<s\le t}|\Delta f^{i}(\alpha_s)| < \infty$, which implies that the process $\{f^{i}(\alpha_t)\}_{t \ge 0}$ is of finite variation, and thus constitutes a special semimartingale.

Let $V^{ij}_{t}$ represent the counting process associated with the transitions of $\alpha_{t}$ from $i$ to $j$, such that:
\begin{align*}
	V_{t}^{ij}&=\sum\limits_{0<s\leq t} f^{i}(\alpha_{s-})f^{j}(\alpha_{s})=\sum\limits_{0<s\leq t} f^{i}(\alpha_{s-})[f^{j}(\alpha_{s})-f^{j}(\alpha_{s-})]\\ 
	&=\sum\limits_{0<s\leq t} f^{i}(\alpha_{s-})\Delta f^{j}(\alpha_{s})=\int_{(0,t]}f^{i}(\alpha_{s-})d f^{j}(\alpha_{s}).
\end{align*}
 Since $f^i(\alpha_{s-})$ is predictable and bounded, its Lebesgue--Stieltjes integral with respect to the finite variation process $f^j(\alpha_s)$ coincides with the stochastic integral of $f^i(\alpha_{s-})$ with respect to the semimartingale $f^j(\alpha_s)$ (cf. \cite{HWY92}), which follows from \eqref{f^i} that
\begin{align*}
	V_{t}^{ij}&=\int_{(0,t]} f^{i}(\alpha_{s-})\bigg[\lambda_{\alpha_{s}j}(v_s)[1-1_{j}(\alpha_s)]-\sum_{l\neq j}\lambda_{jl}(v_s)1_{\{j\}}(\alpha_s) \bigg]ds+\int_{(0,t]}f^{i}(\alpha_{s-})dM^{j}_s\nonumber \\ 
	&=\int_{(0,t]} f^{i}(\alpha_{s-})\lambda_{\alpha_{s}j}(v_s)[1-1_{j}(\alpha_s)] ds+\int_{(0,t]}f^{i}(\alpha_{s-})dM^{j}_s\nonumber\\ 
	&=\int_{(0,t]} f^{i}(\alpha_{s-})\lambda_{ij}(v_{s- })ds+\int_{(0,t]}f^{i}(\alpha_{s-})dM^{j}_s 
\end{align*}
where $\int_{(0,t]} f^{i}(\alpha_{s-}) dM^{j}_s\coloneqq \widetilde{V}^{ij}_t$ is a square-integrable martingale.

Let $V^{j}_t$ represent the counting process for the number of visits to state $j$ by $\alpha_t$ up to time $t$, which can be decomposed as:
\begin{align}\label{numberj}
	V^{j}_{t} &= \sum_{i\neq j} V^{ij}_t= \sum_{i\neq j} \int_{(0,t]} f^{i}(\alpha_{s})\lambda_{ij}(v_s)ds+\sum_{i\neq j} \int_{(0,t]}f^{i}(\alpha_{s-})dM^{j}_s\notag\\ 
	&= \int_{(0,t]} 1_{\{\alpha_{s}\neq j\}}\lambda_{\alpha_{s}j}(v_s)ds+ \int_{(0,t]}1_{\{\alpha_{s-}\neq j\}}dM^{j}_s \coloneqq \int_{(0,t]} n_s(j)ds+\widetilde{V}^{j}_t,
\end{align}
where throughout this paper $n_s(j):=1_{\{\alpha_{s-}\neq j\}}\lambda_{\alpha_{s-}j}(v_{s-})$ and $\widetilde{V}^{j}_t$ is a square-integrable martingale of finite variation. Furthermore, the quadratic variation and its predictable dual projection are given by $[\widetilde{V}^{j}, \widetilde{V}^{j}]_t=[V^{j}, V^{j}]_t=V^{j}_t$ and $\langle \widetilde{V}^{j}, \widetilde{V}^{j} \rangle_t=[\widetilde{V}^{j}, \widetilde{V}^{j}]_t^{p}=V_t^{j,p}=\int_{(0,t]} n_s(j)\, ds$, respectively. Furthermore,  $[\widetilde{V}^{i}, \widetilde{V}^{j}]=\langle \widetilde{V}^{i}, \widetilde{V}^{j} \rangle=0$.

Similarly, let $V_t$ be the counting process that records all state transitions of $\alpha_t$ up to time $t$, which satisfies: $V_{t}=\sum_{j=1}^{d}\sum_{i\neq j} V^{ij}_t= \sum_{j=1}^{d}\int_{(0,t]} n_s(j)ds+\sum_{j=1}^{d}\widetilde{V}^{j}_t$ and we denote $\sum_{j=1}^{d}\widetilde{V}^{j}_t$ by $\widetilde{V}_t$.

We present the canonical semimartingale representation of the semi-Markov process in Theorem \ref{thm:generator}. Our framework includes continuous-time Markov chains as a special case.
\begin{theorem}\label{semimarkovissemimartingale}
	The semi-Markov process presented in Theorem \ref{thm:generator} is a semimartingale with the following canonical semimartingale decomposition:
	\begingroup
\setlength{\jot}{-1pt}
\begin{align}
  \alpha_t &= \alpha_0+\sum_{j=1}^{d}\int_0^t(j-\alpha_s)n_s(j)\,\mathrm{d}s+\sum_{j=1}^{d}\int_{(0,t]}(j-\alpha_{s-})\,\mathrm{d}\widetilde V_s^j,
  \label{canonicalrepresentation_semi}\\
  v_t &= v_0+t-\sum_{j=1}^{d}\int_0^t v_s n_s(j)\,\mathrm{d}s-\sum_{j=1}^{d}\int_{(0,t]}v_{s-}\,\mathrm{d}\widetilde V_s^j.
  \label{canonicalrepresentation_v}
\end{align}
\endgroup
\end{theorem}
\begin{proof}
	It follows directly that $\alpha_t=\alpha_0+\sum_{j=1}^{d}\sum_{i\ne j}\int_{(0,t]}(j-i)\mathbf 1_{\{i\}}(\alpha_{s-})\,\mathrm dV_s^{ij}.$ As $\alpha_t$ experiences only finitely many jumps in finite time, we can still plug the semimartingale decomposition of $V_t^{ij}$ into the above expression to obtain:
    \begingroup
    \setlength{\jot}{0pt}
	\begin{align*}
		\alpha_t&=\alpha_0+\int_{(0,t]} \sum_{j=1}^{d}\sum_{i\neq j} (j-i) 1_{\{i\}}(\alpha_{s})\lambda_{ij}(v_{s})ds+\int_{(0,t]} \sum_{j=1}^{d}\sum_{i\neq j} (j-i) 1_{\{i\}}(\alpha_{s-})dM_{t}^{j}\\ 
		&=\alpha_0+\int_{(0,t]} \sum_{j=1}^{d} (j-\alpha_{s-}) 1_{\{\alpha_{s-}\neq j\}}\lambda_{\alpha_{s-} j}(v_{s-})ds+\int_{(0,t]}  \sum_{j=1}^{d} (j-\alpha_{s-}) 1_{\{\alpha_{s-}\neq j\}}dM_{t}^{j}\\ 
		&=\alpha_0+\int_{(0,t]} \sum_{j=1}^{d} (j-\alpha_{s-}) 1_{\{\alpha_{s-}\neq j\}}\lambda_{\alpha_{s-} j}(v_{s-})ds+\int_{(0,t]}  \sum_{j=1}^{d} (j-\alpha_{s-}) d\widetilde{V}_{t}^{j}, 
	\end{align*}
    \endgroup
	where $v_t$ is the sojourn time of $\alpha_t$ satisfies $v_t=v_0+t-\int_{(0,t]} v_{s-}dV_s$.
\end{proof}
The representations \eqref{canonicalrepresentation_semi}--\eqref{canonicalrepresentation_v}
yield the following corollary, which underpins the martingale
representation theorem.
\begin{corollary}\label{filtration_equivalence}
	For every
	$t\ge0$, $\mathscr F_t
	=
	\mathscr N
	\vee\sigma(\alpha_0,v_0)
	\vee\bigvee_{j=1}^{d}
	\sigma\{V_s^j:0\le s\le t\}.$
\end{corollary}

Finally, we present the martingale representation theorm for squared integrable martingale under the given filtration $\mathbb{F}$. Denote \begingroup
\setlength{\jot}{-5pt}
\[
\begin{aligned}
	F_p^2 := \Big\{r:\Omega\times\mathbb R_+\times E_0\to\mathbb R^n
	&\text{ is }\mathscr P\otimes 2^{E_0}\text{-measurable and }\\
	&\|r\|_{F_p^2}^2:=
	\sum_{j\in E_0}\mathbb E\int_0^\infty
	\|r_s^j\|^2n_s(j)\,\mathrm{d}s<\infty\Big\}.
\end{aligned}
\]
\endgroup and we identify \(r,r'\in F_p^2\) whenever \(\|r-r'\|_{F_{p}^{2}}=0\).
Let $\mathcal M^2$ denote the space of all $\mathbb R^n$-valued
$\mathbb F$-martingales $M=(M_t)_{t\ge0}$ satisfying $ \sup_{t\ge0} \mathbb E|M_t|^2 < \infty.$ For $T>0$, let $\mathcal M^2[0,T]$ denote the corresponding space of martingales on $[0,T]$ satisfying $\sup_{0\le t\le T} \mathbb E|M_t|^2.$ Consider the following closed stable subspace of $\mathcal M^2$ \cite{HWY92}:
\[\begin{aligned}
	\mathcal{M}^{*}:=\biggl\{&m_t=m_0+\sum_{j\in E_0}\int_{(0,t]}r_s^j\,\mathrm{d}\widetilde V_s^j:
	\, t \in (0,\infty),\, m_0\in L^2(\mathscr F_0;\mathbb R^n)\text{ and }r\in F^{2}_{p}\biggr\}.
\end{aligned}\]
Each $m\in\mathcal M^*$ has a purely discontinuous martingale part
$m-m_0$. Define $\mathcal M^*[0,T]$ analogously by taking
$0\le t\le T$ and $r\in F_p^2[0,T]$. This is a closed stable
subspace of $\mathcal M^2[0,T]$. We first prove that
$\mathcal M^*[0,T]=\mathcal M^2[0,T]$ for every $T>0$ and then
deduce that $\mathcal M^*=\mathcal M^2$.
\begin{theorem}\label{martinglerepresentthm4semimarkov_pre}
	Fix any given terminal time \(T>0\), $\mathcal{M}^{*}[0,T]= \mathcal{M}^{2}[0,T]$.
\end{theorem}
\begin{proof}
	  \cite[Theorem~6.16]{HWY92} give $$\mathcal{M}^{*,\perp}[0,T]=\{M\in \mathcal{M}^{2}[0,T]:\, \forall N\in \mathcal{M}^{*}[0,T],\, \mathbb{E}\left[\langle N_T,M_T\rangle\right] =0\}.$$ Hence, proving Theroem \ref{martinglerepresentthm4semimarkov_pre} is equivalent to showing that every \(A\in\mathcal M^{*,\perp}[0,T]\) is indistinguishable from the zero process. It follows from \cite[Theorem 6.13]{HWY92} that $AM$ is a uniformly integrable martingale for any $M\in \mathcal M^{*}$, which leads to $\mathbb{E}[A_0^{T}X]=0$ for any $X\in L^{2}(\mathscr{F}_0)$ and $A_0=0$ almost surely. The proof proceeds in two steps: we first show that \(A\) has no jumps at the times \(T_n\le T\), and then establish that it is constant between the jump time of $(V_t)_{0\le t\le T}$. For notational convenience, set \(H_n=(\alpha_{T_0},T_0,  \alpha_{T_1},T_1,\ldots,\alpha_{T_n},T_n)\) and denote $\pi_n(H_n)=(\alpha_{T_n}, T_n)$ throughout this proof.
	
	\textit{Step 1.} By \(\mathscr F_{T_n}=\sigma(H_n)\vee\sigma(\mathscr N)\)
	and Doob's measurability theorem, there exist measurable
	functions \(\phi_n\) such that
	\(A_{T_n}=\phi_n(H_n)\) almost surely for all \(n\ge1\). Define
	\[
	g(s,j):=\sum_{n=1}^{\infty}
	\bigl[\phi_n(H_{n-1},s,j)-A_{s-}\bigr]
	\mathbf 1_{\{T_{n-1}<s\le T_n\}},
	\qquad (s,j)\in(0,T]\times E_0.
	\]
	Then \(g(\cdot,j)\) is predictable for each \(j\in E_0\).
	Set \(g^k:=g\mathbf 1_{\{\|g\|\le k\}}\), \(k\ge1\). Then we get $N_t^{k}:=\sum_{j\in E_0}\int_{(0,t]} g^{k}(s,j) d\widetilde{V}_s^{j}$ belonging to $\mathcal{M}^{*}[0,T].$ Combing this with \cite[Theorem 6.23]{HWY92} guarantees that
	\begin{align*}
		\mathbb{E}\bigg[\sum_{n=1}^{\infty} 1_{\{T_n\le T,\, \|\Delta A_{T_n}\|\le k\}} \|\Delta A_{T_n}\|^2\bigg]&=\mathbb{E}\bigg[\sum_{n=1}^{\infty} 1_{\{T_n\le T\}}g^{k,T}(T_n, \alpha_{T_n}) \Delta A_{T_n}\Delta V_{T_n}\bigg]\\
		&=\mathbb{E}\bigg[\sum_{0< s\le T} \langle\Delta N_s^{k},\Delta A_s\rangle\bigg]=\mathbb{E}\langle N_T^{k}, A_T\rangle=0,
	\end{align*}
	which leads to $\mathbb{E}\left[\sum_{n=1}^{\infty} 1_{\{T_n\le T\}} \|\Delta A_{T_n}\|^2\right]=0$ by Monotone Convergence Theorem and $A_{T_n}=A_{T_n-}$ almost surely on $\{T_n\le T\}$. Hence, there exists a set \(\Omega_0\in\mathscr F_0\) with
	\(\mathbb P(\Omega_0)=1\) such that
	\(A_{T_n}(\omega)=A_{T_n-}(\omega)\)
	for every \(\omega\in\Omega_0\) and every \(n\ge1\) satisfying
	\(T_n(\omega)\le T\).
	
	\textit{Step 2.} We begin by introducing two transition kernels: a probability kernel $L$ from $E$ to
	$(\mathbb{R}_{+},\mathscr B(\mathbb{R}_{+}))$, defined by $L(i,m,[0,t])
	=P_i(t-m)$ for any $(i,m)\in E$
	and a finite transition kernel \(K\) from
	\(E^{n}\) to
	\((\mathbb R_+,\mathscr B(\mathbb R_+))\), 
	\[
	K(h,D)=
	\mathbb E\left[
	A_{T_{n+1}\wedge T}\,
	\mathbf 1_{\{T_{n+1}\in D\}}
	\,\middle|\, H_n=h
	\right],
	\] satisfying $K(H_n,D)=\mathbb E\left[A_{T_{n+1}\wedge T}\,\mathbf 1_{\{T_{n+1}\in D\}} \,\middle|\, \mathscr F_{T_n}\right]$. It follows from $A$ is squared integrable that \(K(H_n,[0,\infty))\) is finite, \(\mathbb P\)-a.s, or, equivalently,  \(K(h,[0,\infty))\) is finite for
	\((\mathbb P\circ H_n^{-1})\)-almost every \(h\).
	Similarly, \(K(h,\cdot)\ll L(\pi_n(h),\cdot)\) for
	\((\mathbb P\circ H_n^{-1})\)-almost every \(h\).
    Furthermore, for any given history $h$, define
	\begin{equation}\label{conditional expectation}
		f_h(t):=\frac{K(h,(t,\infty))}{L(\pi_{n}(h),(t,\infty))},\quad\text{for any }t\ge 0,
	\end{equation}
	where $L(\pi_{n}(h),(t,\infty))=0$ leads to $K(h,(t,\infty))$.
	
	Then we are going to show that $A_t=f_{H_n}(t)$ almost surely
	 on $\{T_n\le t<T_{n+1}\}$. To this end, for every
	 bounded, nonnegative, $\mathscr F_t$-measurable random variable
	 $b$, we have $1_{\{T_n\le t< T_{n+1}\}}b=1_{\{T_n\le t< T_{n+1}\}}\tilde b(H_n)$ $\mathbb P\text{-a.s.},$ where $\tilde b:E^n\to\mathbb R$ is Borel measurable. This, together with \eqref{conditional expectation} and Doob's stopping time theorem, shows
	 \begin{align*}
	 	\mathbb{E}[A_t1_{\{T_n\le t< T_{n+1}\}}b]&=\mathbb{E}[A_{T\wedge T_{n+1}}1_{\{T_n\le t< T_{n+1}\}}\tilde b(H_n)]\\
	 	&=\mathbb{E}[
		f_{H_n}(t)L(\alpha_{T_n},T_n, (t,\infty))1_{\{T_n\le t\}}\tilde b(H_n)]\\
		&=\mathbb{E}[
		f_{H_n}(t)1_{\{T_n\le t< T_{n+1}\}}\tilde b(H_n)]=\mathbb{E}[
		f_{H_n}(t)1_{\{T_n\le t< T_{n+1}\}}b],
	\end{align*}
	which leads to 
	\begin{align}\label{identical}
		 A_t1_{\{T_n\le t<T_{n+1}\}}=f_{H_n}(t)1_{\{T_n\le t<T_{n+1}\}}\quad\mathbb{P}\text{-almost surely.}
	\end{align} Similarly, there exists a set \(\Omega_1\in\mathscr F_0\) with
	 \(\mathbb P(\Omega_1)=1\) such that, for every
	 \(\omega\in\Omega_1\) and every \(n\),
	 \(A_t(\omega)=f_{H_n(\omega)}(t)\)
	 whenever \(T_n(\omega)\le t<T_{n+1}(\omega)\).

	 We subsequently restrict the sample on $\Omega_0\cap\Omega_1.$ Furthermore, it follows from the conclusion in Step 1 that $A_{T_{n+1}\wedge T}=f_{H_n}(T_{n+1}-)$ on $\{T_{n+1}\le T\},$ which leads to \begin{align}\label{m2rep_1}
	 	K(h,D)
	 	&=
	 	\mathbb E\left[
	 	A_{T_{n+1}\wedge T}\,\mathbf 1_D(T_{n+1})
	 	\,\middle|\, H_n=h
	 	\right] \notag\\
	 	&=
	 	\mathbb E\left[
	 	f_h(T_{n+1}-)\,\mathbf 1_D(T_{n+1})
	 	\,\middle|\, H_n=h
	 	\right] =
	 	\int_D f_h(s-)\,L(i,a,\mathrm{d}s),
	 \end{align}
	  for the given history $H_n(\omega)=h$, $\pi_n(h)=(i,a)$ and $D\in\mathscr B((a,T])$. Define \(k(t):=K(h,(t,\infty))\) and
	  \(l(t):=L(i,a,(t,\infty))\) for \(t\ge a\),
	  both of which are right-continuous functions of finite variation. Hence, \eqref{m2rep_1} implies that $\mathrm{d}k(t)=f_h(t-)\,\mathrm{d}l(t)$ for any $t\in(a,T]$.
	It follows from \eqref{conditional expectation} that $k(u)-k(v)
	=K(h,(u,v])=f_h(u)l(u)-f_h(v)l(v) $ for any $a\le u<v\le T$ and $k(v)-k(u)
	=\int_{(u,v]} f_h(s-)\,\mathrm{d}l(s)+\int_{(u,v]} l(s)\,\mathrm{d}f_h(s)$ by integration by parts for Lebesgue-Stieltjes integrals. Substituting this into \eqref{m2rep_1} gives that $\int_{(u,v]} l(s)\,\mathrm{d}f_h(s)=0$ for any $a\le u<v\le T$. And we have $f_h(t)=f_h(a)$ for any $t\in (a,T]$ by \eqref{conditional expectation}. By \eqref{identical} , $A_{T_{n+1}}1_{\{T_{n+1}\le T\}}=f_{H_n}(T_{n})1_{\{T_{n+1}\le T\}}=A_{T_n}1_{\{T_{n+1}\le T\}}$ and $A_t1_{\{T_n\le t<T_{n+1}\le T\}}=A_{T_n}1_{\{T_n\le t<T_{n+1}\le T\}}$ on $\Omega_0\cap\Omega_1$. Finally, $A$ is indistinguishable with $0$ by induction.
\end{proof}

 We next extends the finite-horizon representation to the infinite-horizon setting. 
\begin{theorem}\label{martinglerepresentthm4semimarkov}$\mathcal{M}^{*}= \mathcal{M}^{2}.$
\end{theorem}
\begin{proof}
	Let \(A\in\mathcal M^2\).
	By the martingale convergence theorem,
	\((A_N)_{N\ge1}\) is a Cauchy sequence in \(L^2\).
	For each integer \(N\ge1\), Theorem
	\ref{martinglerepresentthm4semimarkov_pre} yields an integrand \(r^N\in F_p^2[0,N]\) such that $A_t=A_0+\sum_{j\in E_0}\int_{(0,t]}
	r^N(s,j)\,\mathrm d\widetilde V_s^j,$ $0\le t\le N.$ Extend \(r^N\) by zero on \((N,\infty)\), retaining the same
	notation. For integers \(M>N\),
	\(\bigl\|r^N-r^M\mathbf 1_{[0,N]}\bigr\|_{F_p^2}^2
	=\mathbb E\|A_N-\mathbb E[A_M\mid\mathscr F_N]\|^2=0\).
	Thus, these integrands are identical in \(F_p^2\) on overlapping
	intervals. Moreover, the isometry yields
	\(\|r^M-r^N\|_{F_p^2}^2=\mathbb E\|A_M-A_N\|^2\to0\)
	as \(M,N\to\infty\).
	Hence, \((r^N)_{N\ge1}\) is a Cauchy sequence in \(F_p^2\),
	and completeness ensures the existence of \(r\in F_p^2\)
	such that \(r^N\to r\) in \(F_p^2\).
	
	For each fixed \(N\), the consistency relation implies
	\(\bigl\|r 1_{[0,N]}-r^N\bigr\|_{F_p^2}
	\le\|r-r^M\|_{F_p^2}\) for every \(M>N\) and we obtain
	\(r\mathbf 1_{[0,N]}=r^N\) in \(F_p^2\).
	By the stochastic integral isometry and Doob's inequality,
	the corresponding stochastic integrals are indistinguishable
	on \([0,N]\), which leads to $A_t=A_0+\sum_{j\in E_0}\int_{(0,t]}
	r(s,j)\,\mathrm d\widetilde V_s^j,$ $t\ge0.$
\end{proof}

The marked point-process framework of \cite{D76,J75} covers Markov renewal processes and hence our semi-Markov construction. Jacod~\cite{J75} obtains a local martingale representation via a change of measure, but the associated predictable dual projections involve stopping-time constructions that complicate explicit calculations. Using the orthogonal decomposition of the Hilbert space of square-integrable martingales, we give a direct, nonconstructive proof of Theroem \ref{martinglerepresentthm4semimarkov}. Its representation in terms of the explicitly identified compensated counting processes $\widetilde V^j$ provides a simpler formulation for the subsequent BSDE and stochastic control analysis.

\section{Maximum principle}
\subsection{Spaces of integrands and a martingale representation theorem}
Let \(T>0\) be a finite time horizon and \((\Omega,\mathscr F,\mathbb P)\) a probability space. Consider an \(l\)-dimensional standard Wiener process \(\{B_t\}_{0\le t\le T}\), independent of the semi-Markov process \(\{\alpha_t\}_{t\ge0}\) satisfying the assumptions of Theorem \ref{thm:generator} and $v_0$. Let \(\mathbb F=(\mathscr F_t)_{0\le t\le T}\) be the filtration defined by \[\mathscr F_t=\sigma\{B_s,\alpha_s:0\le s\le t\}\vee\sigma\{v_0\}\vee\mathcal N,\qquad t\in[0,T],\] where \(\mathcal N\) denotes the collection of all \(\mathbb P\)-null sets and their subsets, and
\(\sigma_1\vee\sigma_2\) denotes the \(\sigma\)-algebra
generated by \(\sigma_1\cup\sigma_2\).
The filtration \(\mathbb F\) is complete and right-continuous
and therefore satisfies the usual conditions.
We denote the predictable and progressive \(\sigma\)-algebras
by \(\mathscr P\) and \(\mathscr G\), respectively.

The notation \(\mathscr L(\mathbb R^d,\mathbb R^{n\times l})\)
denotes the space of continuous linear operators from
\(\mathbb R^d\) to \(\mathbb R^{n\times l}\).
Each \(A\in\mathscr L(\mathbb R^d,\mathbb R^{n\times l})\)
is represented by \(A=(A^1,\ldots,A^d)\), where
\(A^i\in\mathbb R^{n\times l}\) for \(i=1,\ldots,d\),
and is equipped with the norm
\(\|A\|=(\operatorname{tr}(A^\top A))^{1/2}\).
We also introduce the following function spaces.
Let \(\mathcal H\) be a finite-dimensional vector space.
\begin{itemize}
\setlength{\itemsep}{1pt}
\setlength{\parsep}{0pt}
\setlength{\parskip}{0pt}
\setlength{\abovedisplayskip}{0pt}
\setlength{\belowdisplayskip}{0pt}
\setlength{\abovedisplayshortskip}{0pt}
\setlength{\belowdisplayshortskip}{0pt}
	\item $S^{2}$, the space of $\mathscr{F}_t$-adapted processes $X: [0,T]\times \Omega \rightarrow \mathcal{H}$ with continuous sample paths, \textit{s.t.}
	\[
	\|X\|^{2}_{S^{2}}:=\mathbb{E}\left[\sup_{0\le t\le T} \|X_t\|^{2}\right] < \infty;
	\]
	
	\item $D^{2}$, the space of $\mathscr{F}_t$-adapted processes $X: [0,T]\times \Omega \rightarrow \mathcal{H}$ with c\`adl\`ag sample paths, \textit{s.t.}
	\[
	\|X\|^{2}_{D^{2}}:=\mathbb{E}\left[\sup_{0\le t\le T} \|X_t\|^{2}\right] < \infty;
	\]
	
	\item $L_{p}^2$, the space of $\mathscr{P}$-measurable process $f:[0,T]\times \Omega \rightarrow \mathscr{L}(\mathbb{R}^{l},\mathcal{H})$, \textit{s.t.}
	\[
	\|f\|^{2}_{L_p^2}:=\mathbb{E}\left[\int_0^T\|f(s)\|^2\,ds\right] < +\infty;
	\]
	
	\item $\mathscr{M}_{\nu} := \mathscr{M}(E_0,2^{E_0},\nu; \mathcal{H})$, the set of measurable functions from $(E_0,2^{E_0},\nu)$ to $\mathcal{H}$ endowed with the topology of convergence in measure, where $\nu(A):=\sum_{j=1}^{d}\delta_j(A)$, for any $A\in 2^{E_0}$;
	
	\item for $r\in \mathscr{M}_{\nu}$ and $t\in [0,T]$,
	\begin{align}\label{newnorm}
		|r|_t=\left[\int_{E_0}\lVert r(e)\rVert ^{2}n_t(e)\nu(de)
		\right]^{\frac{1}{2}}.
	\end{align}
\end{itemize}

 To formulate the standard representation and the existence and uniqueness of solutions of BSDEs in the filtration generated by independent Brownian motion and Semi-Markov process, the martingale representation under the $\mathbb{F}$, namely, Theorem \ref{martingalerepresentationthm}, is indispensable. These results provide the analytical foundation for the subsequent stochastic maximum principle.
\begin{theorem}\label{martingalerepresentationthm}
	Given $\xi \in L^2(\mathscr{F}_T;\mathcal{H})$, there exist unique $(q, r) \in L_{p}^2 \times F_{p}^2$ such that $\xi = \mathbb{E}[\xi|\mathscr{F}_0] + \int_0^T q(s)\,dB_s + \sum_{i=1}^d\int_{(0,T]}  r(s,i)\,d\widetilde{V}_s^i.$
\end{theorem}
\begin{proof}
    Since $\mathcal H$ is finite-dimensional, it suffices to prove the result for $\mathcal H=\mathbb R$. The general case follows by applying the scalar result to each coordinate of $\xi$ in an orthonormal basis of $\mathcal H$. In this proof, let \(\mathbb H=(\mathscr H_t)_{0\le t\le T}\)
	and \(\mathbb G=(\mathscr G_t)_{0\le t\le T}\) denote the
	independent filtrations defined by $\mathscr H_t = \sigma\{B_s:0\le s\le t\}\vee\mathcal N$ and $\mathscr G_t = \sigma\{V_s^i:0\le s\le t,\ i=1,\ldots,d\}
	\vee\sigma\{\alpha_0,v_0\}\vee\mathcal N$ with \(\mathscr F_T=\mathscr H_T\vee\mathscr G_T\). Denote
    \begingroup
    \small
	\begin{align*}
		\mathcal{D}:=\Biggl\{&\xi = \mathbb{E}[\xi|\mathscr{F}_0] + \int_0^T q(s)\,dB_s + \sum_{i=1}^d\int_{(0,T]}  r(s,i)\,d\widetilde{V}_s^i,\, \xi \in L^2(\mathscr F_T;\mathbb R),\,(q,r)\in L_{p}^2 \times F_{p}^2  \Biggr\}
	\end{align*}
    \endgroup
	and $\mathcal{D}$ is a closed subspace in $L^2(\mathscr{F}_T;\mathbb{R})$.
	
	Theorem \ref{martinglerepresentthm4semimarkov_pre} and \cite[Theorem 5.18]{GF16} together imply that for any bounded \(\mathscr{H}_{T}\)-measurable random variable \(U\) and bounded \(\mathscr{G}_{T}\)-measurable random variable \(V\), we have
    \begin{align*}
        U=\mathbb{E}[U]+\int_{0}^{T}q(s)dB_s,\,\, V=\mathbb{E}[V|\mathscr{G}_0]+\sum_{j\in E_0}\int_{(0,T]}r(s,j)d\widetilde{V}^{j}_s,
    \end{align*}
     where $q\in L^{2}_{\mathbb{H},p}$ and $r\in F^{2}_{\mathbb{G},p}$. Moreover, let $(U_t)_{0\le t\le T}$ and $(V_t)_{0\le t\le T}$ be the c\`adl\`ag modification of $(\mathbb{E}[U|\mathscr{H}_t])_{0\le t\le T}$ and $(\mathbb{E}[V|\mathscr{G}_t])_{0\le t\le T}$ respectively. And by the independence of $\mathbb{H}$ and $\mathbb{G}$, we have $\mathbb{E}[UV|\mathscr{F}_t]=\mathbb{E}[U|\mathscr{H}_t]\mathbb{E}[V|\mathscr{G}_t]$ and $UV$ is $\mathscr{F}_{T}$-measurable and bounded. Combing this with It\^o's formula\cite{HWY92}, we derive
	\begin{align}\label{rep4UV}
		U_tV_t=\mathbb{E}[U]\mathbb{E}[V|\mathscr{G}_0]+\sum_{j\in E_0}\int_{(0,t]}U_{s-}r(s,j)d\widetilde{V}^{j}_s+\int_{0}^{t}V_{s-}q(s)dB_s,
	\end{align}
	where $\|U_{-}r\|^{2}_{F^{2}_p} <\infty$ and $\|V_{-}q\|^2_{L^2_p}<\infty$ and $UV\in \mathcal{D}$. And we conclude that $\mathcal{K}:=\text{span}\bigl\{UV: U\in L^\infty(\mathscr H_T),\;
		V\in L^\infty(\mathscr G_T)\bigr\}
		\subseteq\mathcal D.$ Finally, since $\mathcal{K}$ is dense in \(L^2(\mathscr{F}_{T})\),
	we conclude that \(\mathcal D=L^2(\mathscr{F}_{T})\) by It\^o's isometry.
	
\end{proof}

Having given the representation theorem of $L^{2}(\mathscr{F}_{T})$, the standard BSDEs under the $\mathbb{F}$ are of the form \cite{CM08}:
\begin{align}\label{functionbsde}
	\begin{cases}
		-dY_t = g(t,Y_t,Z_t,r(t,\cdot))\,dt - Z_t dB_t - \sum_{i=1}^d r(t,i)\,d\widetilde{V}_t^i \\
		Y_T = \xi,
	\end{cases}
\end{align}
where $g: \Omega \times [0,T] \times \mathcal{H} \times \mathscr{L}(\mathbb{R}^{l}; \mathcal{H}) \times \mathscr{M}_{\nu} \to \mathcal{H}$ is $\mathscr{G}\otimes \mathscr{B}(\mathcal{H})\otimes \mathscr{B}(\mathscr{L}(\mathbb{R}^{l};\mathcal{H}))\otimes \mathscr{B}(\mathscr{M}_{\nu})$-measurable. To guarantees the existence and uniqueness of the solution of BSDEs, we present the following assumption.

\begin{Assumption}\label{assumption_BSDE}
	\mbox{}
	\begin{itemize}
		\item[(i)] $\xi \in L^2(\mathscr{F}_T;\mathcal{H})$ and $\mathbb{E}\left[\left(\int_{0}^{T}\|g(t, 0, 0, 0)\|dt\right)^{2} \right]< +\infty$.
		\item[(ii)] $g$ is Lipschitz continuous with respect to $(y, z, v)$ in the sense that for any $(t,\omega) \in [0, T]\times \Omega$ and $(y, z, v), (y', z', v') \in \mathcal{H} \times \mathscr{L}(\mathbb{R}^{l};\mathcal{H}) \times \mathscr{M}_\nu$,
		\begin{align}
			\|g(t, y, z, v) - g(t, y', z', v')\| \le L(\|y - y'\| + \|z - z'\| + |v - v'|_t). \label{lipschitiz}
		\end{align}
	\end{itemize}
\end{Assumption}
Whereas \cite{CM08} requires
$\mathbb{E}[\int_0^T\|g(t,0,0,0)\|^2\,dt]$ to be finite,
we establish existence and uniqueness for BSDEs with semi-Markov
jumps \eqref{functionbsde} under the weaker condition that
$\mathbb{E}\bigl[(\int_0^T\|g(t,0,0,0)\|\,dt)^2\bigr]$
is finite. For notational convenience, set
$\|(Y,Z,r)\|^2:=\|Y\|_{D^2}^2+\|Z\|_{L_p^2}^2+\|r\|_{F_p^2}^2$. 
The proof of the following theorem is deferred to the appendix.

\begin{theorem}\label{solution}
	Suppose that Assumptions \ref{assumption_BSDE} hold. Then, the BSDE \eqref{functionbsde} admits a unique solution $(Y, Z, r) \in D^{2} \times L^{2}_{p} \times F^{2}_{p}$. Furthermore, for $k=1,2$, let $(Y^k, Z^k, r^k)$ denote the solution to the following BSDE:
	\begin{equation}\label{bsdek}
		Y_t^{k} = \xi^{k} + \int_{t}^{T} g^{k}(s, Y^{k}_s, Z^{k}_s, r^{k}(s, \cdot)) \, ds - \int_{t}^{T} Z^{k}_s \, dB_s - \sum_{i=1}^{d} \int_{(t,T]} r^{k}_s(i) \, d\widetilde{V}_s(i).
	\end{equation}
	Then, we have the following estimate for the solutions:
    \begingroup
    \small
	\begin{align*}
		&\|(Y^1-Y^2, Z^1-Z^2, r^1-r^2)\|^{2} \\
		&\le C_{L,2,T} \left[\mathbb{E}\|\xi^1 - \xi^2\|^{2} + \mathbb{E} \left( \int_{0}^{T} \big\| g^{1}(s, Y^{2}_s, Z^{2}_s, r^{2}(s, \cdot)) - g^{2}(s, Y^{2}_s, Z^{2}_s, r^{2}(s, \cdot)) \big\| \, ds \right)^{2} \right],
	\end{align*}
    \endgroup
	where $C_{L,2,T} > 0$ is a constant depending only on $L$, $2$, and $T$.
\end{theorem}
\subsection{Formulation of the optimal control problem and basic assumptions}\label{sec:formulation}In this section, we investigate a stochastic control problem governed by the following coupled forward-backward system with semi-Markovian regime-switching:
\begin{equation}\label{statefuction} 
	\left\{
	\begin{aligned}
		dx_t &= f(t, \alpha_t, x_t, u_t)\mathrm{d}t + \sigma(t, \alpha_t, x_t, u_t)\mathrm{d}B_t, \\
		-dy_t &= g(t, \alpha_t, x_t, y_t, z_t, (r_t(1)n_t(1),\cdots,r_t(d)n_t(d)), u_t)dt\\
		&\quad - z_tdB_t- \sum_{i=1}^{d}r_t(i)d\widetilde{V}_{t}^{i}, \\
		x_0&=x,\quad y(T)=\Upsilon(x_T),
	\end{aligned}
	\right.
\end{equation}
In the above formulation, the mappings $f:[0,T]\times E_0\times\mathbb{R}^{n}\times U\rightarrow \mathbb{R}^{n}$, $\sigma:[0,T]\times E_0\times\mathbb{R}^{n}\times U\rightarrow \mathscr{L}(\mathbb{R}^{l};\mathbb{R}^{n})$, $g:[0,T]\times E_0\times\mathbb{R}^{n}\times\mathbb{R}^{m}\times \mathscr{L}(\mathbb{R}^{l};\mathbb{R}^{m})\times\mathscr{L}(\mathbb{R}^{d};\mathbb{R}^{m}) \times U\rightarrow \mathbb{R}^{m}$ are all specified as deterministic and Borel measurable functions. $\Upsilon:\Omega\times\mathbb{R}^{n}\rightarrow\mathbb{R}^{m}$ is $\mathscr{F}_T\times\mathscr{B}(\mathbb{R}^{n})/\mathscr{B}(\mathbb{R}^{m})$ measurable. Moreover, the control domain $U$ forms a nonempty convex subset of $\mathbb{R}^{k}$. To streamline the notation, we adopt the vectorial representation $r_tn_t=(r_t(1)n_t(1),\dots,r_t(d)n_t(d))$.

We define $\mathcal{U}_{ad}$ as the class of admissible controls, consisting of all $U$-valued, $\mathscr{P}$-measurable processes $v$ that satisfy the integrability condition $\mathbb{E}\int_{0}^{T}\|v(t)\|^2 dt < \infty$. Define the cost functional as follows,
\begin{align}\label{indexfunctional}
	\mathcal{J}(u) = \mathbb{E}  \int_{0}^{T} \ell(t, \alpha_t, x_t, y_t, z_t, r_t n_t, u_t) \mathrm{d}t + \mathbb{E}\phi(x_T) + \mathbb{E}\psi(y_0)
\end{align}
where $\ell$ is a given measurable deterministic real valued function and $\phi:\Omega\times\mathbb{R}^n\to \mathbb{R}$ and $\psi:\Omega\times\mathbb{R}^m\to \mathbb{R}$ are $\mathscr{F}_T\times\mathscr{B}(\mathbb{R}^{n})$ and $\mathscr{F}_0\times\mathscr{B}(\mathbb{R}^{m})$ measurable respectively. Accordingly, the optimal control problem investigated in this study aims to minimize the objective functional \eqref{indexfunctional} over the entire admissible space $\mathcal{U}_{ad}$. Throughout the rest of the paper, we make the following standing assumptions.
\begin{Assumption}\label{model}
 \setlength{\abovedisplayskip}{4pt}
  \setlength{\belowdisplayskip}{4pt}
  \setlength{\abovedisplayshortskip}{4pt}
  \setlength{\belowdisplayshortskip}{4pt}
	\mbox{}
	\begin{itemize}
		\item[(i)] \textit{Assume that $ \int_0^T \|f(t,i,0,0)\|\,\mathrm{d}t$, $\int_0^T \|\sigma(t,i,0,0)\|^2\,\mathrm{d}t$, $\int_0^T \|g(t,i,0,0,0,0,0)\|\,\mathrm{d}t$, $\int_0^T |\ell(t,i,0,0,0,0,0)|\,\mathrm{d}t$, $\mathbb{E}\|\Upsilon(0)\|^2$, $\mathbb{E}|\phi(0)|$ and $\mathbb{E}|\psi(0)|$ are finite for every $i\in E_0$.}
		\item[(ii)] \textit{The functions $f, \sigma$, and $g$ are uniformly Lipschitz continuous with respect to $(x, u, y, z, r)$ with Lipschitz constant $L$.}
		\item[(iii)] \textit{The functions $f, \sigma, g, \Upsilon, l, \phi$ and $\psi$ are continuously differentiable with respect to the variables $(x,y,z,r,u)$. Furthermore, there exists a constant $L>0$, independent of $t\in[0,T]$ and $i\in E_0$, such that the relevant partial derivatives of $f$, $\sigma$, $g$, and $\Upsilon$ are bounded by $L$, while those of $l$, $\phi$, and $\psi$ are bounded by $L(1+\|x\|+\|y\|+\|z\|+\|r\|+\|u\|)$, for all admissible arguments.}
	\end{itemize}
\end{Assumption}

Conditions (i) and (ii) in Assumption \ref{model} guarantee the existence of a unique solution $(x,y,z,r) \in S^{2} \times D^{2} \times L^{2}_{p} \times F^{2}_{p}$ to the FBSDE \eqref{statefuction}.

\subsection{Necessary conditions}
This section is dedicated to deriving the necessary stochastic maximum principle for the optimal control problems formulated in Section \ref{sec:formulation}. By employing the classical convex variation technique, we establish both the necessary conditions for optimality. Let \(\bar u\) be an optimal control for \eqref{statefuction},
with state trajectory \((\bar x,\bar y,\bar z,\bar r)\).
For \(u\in\mathcal U_{ad}\) and \(\varepsilon\in[0,1]\),
define \(u^\varepsilon=\bar u+\varepsilon(u-\bar u)\),
with corresponding state trajectory
\((x^\varepsilon,y^\varepsilon,z^\varepsilon,r^\varepsilon)\).

We introduce the following variational equation, which is a linear FBSDE with Semi-Markovian jumps:
\begingroup
\setlength{\jot}{-0pt}
\begin{equation}\label{variation}
	\left\{
	\begin{aligned}
		\mathrm{d}\hat{x}_t &= (\bar{f}_x\hat{x}_t + \bar{f}_u (u_t-\bar{u}_t) )\mathrm{d}t + (\bar{\sigma}_x\hat{x}_t + \bar{\sigma}_u (u_t-\bar{u}_t))\mathrm{d}B_t, \\
		-\mathrm{d}\hat{y}_t &= \Big[ \bar{g}_x\hat{x}_t + \bar{g}_y\hat{y}_t + \bar{g}_{z}\hat{z}_t + \sum_{j\in E_0} \bar{g}_{r_j}\hat{r}_t(j)n_t(j) + \bar{g}_u (u_t-\bar{u}_t) \Big] \mathrm{d}t\\
		&\qquad - \hat{z}_t\mathrm{d}B_t - \sum_{j\in E_0} \hat{r}_t(j)\mathrm{d}\widetilde{{V}}_t^j, \\
		\hat{x}_0& = 0, \quad \hat y_T = \Upsilon_x(\bar{x}_T)\hat{x}_T,
	\end{aligned}
	\right.
\end{equation}
\endgroup
where $\bar{f}_x=f_x(t,\alpha_t, \bar{x}_t, \bar{u}_t)$, $\sigma=(\sigma^1,\sigma^2,\cdots,\sigma^l)$, $z=(z^1,z^2,\cdots,z^l)$ and $B^{k}$ be the k-th component of $B$. It is easy to check that the coefficients of \eqref{variation} satisfy the standard Lipschitz and integrability conditions, which guarantees the existence of a unique solution $(\hat{x}, \hat{y}, \hat{z}, \hat{r}) \in S^{2} \times D^{2} \times L^{2}_{p} \times F^{2}_{p}$.

\begin{lemma}\label{variation_estimation}
	We have the following estimations: $\lim_{\varepsilon \to 0+}  \left\|  \frac{x^{\varepsilon} - \bar{x}}{\varepsilon} - \hat{x} \right\|_{S^2}^2  = 0$, $\lim_{\varepsilon \to 0+}  \left\|  \frac{y^{\varepsilon} - \bar{y}}{\varepsilon} - \hat{y} \right\|_{D^2}^2 = 0$, $\lim_{\varepsilon \to 0+} \left\|  \frac{z^{\varepsilon} - \bar{z}}{\varepsilon} - \hat{z} \right\|_{L_p^2}^2  = 0$, $\lim_{\varepsilon \to 0+}  \left\|  \frac{r^{\varepsilon} - \bar{r}}{\varepsilon} - \hat{r}\right\|_{F_p^2}^2 = 0.$
\end{lemma}
\begin{proof}
The standard first-order variational estimate for the forward
equation (see \cite{YZ99}) yields $\lim_{\varepsilon\downarrow0}
	\left[
	\left\| \varepsilon^{-1}(x_t^\varepsilon-\bar x_t)-\hat x_t\right\|_{S^2}^2+\|x_t^\varepsilon-\bar x_t\|_{S^2}^2\right]=0.$ Moreover, the estimation in Theorem~\ref{solution} implies $\lim_{\varepsilon\downarrow0}\|(y^\varepsilon-\bar y, z^\varepsilon-\bar z, r^\varepsilon-\bar r) \|^{2}=0.$ For notational convenience, set $\hat y_t^\varepsilon:=(y_t^\varepsilon-\bar y_t)/\varepsilon$, and define $\hat x_t^\varepsilon$, $\hat r_t^\varepsilon$ and $\hat z_t^\varepsilon$ analogously.
    
By integration by parts and \eqref{variation}, we have
\begin{align}
		\hat{y}^{\varepsilon}_t
		=  \int_{0}^{1}\Upsilon_x\big(&\theta x^{\varepsilon}_T+(1-\theta)\bar{x}_{T}\big) \, \mathrm{d}\theta\,\hat{x}^{\varepsilon}_T  + \int_{t}^{T} \bigg[  \int_{0}^{1}g_x^{\theta} \,\mathrm{d}\theta\,  \hat{x}^{\varepsilon}_s  +  \int_{0}^{1}g_y^{\theta} \,\mathrm{d}\theta \,\hat{y}^{\varepsilon}_s  + \int_{0}^{1}g_{z}^{\theta} \,\mathrm{d}\theta\,\hat{z}^{\varepsilon}_s \notag \\
		 &+ \sum_{j\in E_0}  \int_{0}^{1}g_{r_jn(j)}^{\theta} \,\mathrm{d}\theta\, \hat{r}^{\varepsilon}_s(j) n_s(j) + \int_{0}^{1}g_u^{\theta} \,\mathrm{d}\theta\,\, (u_s-\bar{u}_s) \bigg] \mathrm{d}s \notag \\
		& - \int_{t}^{T} \hat{z}_s^{\varepsilon} \mathrm{d}B_s - \sum_{i=1}^{d}\int_{t}^{T} \hat{r}^{\varepsilon}_s(i)\,\, \mathrm{d}\widetilde{V}_{s}^{i},\label{bsde}
		\end{align}
where $g^{\theta} = g\big(s, \alpha_s, \bar{x}_s + \theta(x^{\varepsilon}_s - \bar{x}_s), \bar{y}_s + \theta(y^{\varepsilon}_s - \bar{y}_s), \bar{z}_s + \theta(z^{\varepsilon}_s - \bar{z}_s), \big(\bar{r}_s + \theta(r^{\varepsilon}_s - \bar{r}_s)\big)n_s, \bar{u}_s + \theta(u^{\varepsilon}_s - \bar{u}_s)\big)$. From the Lipschitz condition and $L^2$ convergences, the terminal term of the BSDE is shown to be square‑integrable. Hence, applying the estimate for solutions of BSDEs in Theorem \ref{solution}, we obtain $\left\|\left(\hat{y}^{\varepsilon}  - \hat{y},\hat{z}^{\varepsilon} - \hat{z},\hat{r}^{\varepsilon} - \hat{r}\right)\right\|^{2}$ is bounded by
{\small\begin{align*}
	 &C_{L,2,T}\mathbb E\biggl[\bigg\|
	\int_0^1\Upsilon_x^\theta\,\mathrm{d}\theta\,\hat{x}_T^{\varepsilon}-\Upsilon_x(\bar x_T)\hat x_T
	\bigg\|^2+\int_0^T
	\left\|
	\left(\int_0^1 g_x^\theta\,\mathrm{d}\theta\right)\hat{x}_s^{\varepsilon}
	-\bar g_x\hat x_s\right\|^2\mathrm{d}s 
	\notag\\
	&\qquad\quad\quad+\int_0^T\left\|\left(\int_0^1 g_y^\theta\,\mathrm{d}\theta-\bar g_y\right)\hat y_s\right\|^2\,\mathrm{d}s	+\int_0^T\left\|\left(\int_0^1 g_{z}^\theta\,\mathrm{d}\theta-\bar g_{z}\right)\hat z_s\right\|^2\,\mathrm{d}s\nonumber\\
	&\qquad\quad\quad+c\int_0^T\left|\left(\int_0^1 g_{rn}^\theta\,\mathrm{d}\theta-\bar g_{rn}\right)\hat r_s\right|_s^2 \,\mathrm{d}s+\int_0^T\left\|\left(\int_0^1 g_u^\theta\,\mathrm{d}\theta-\bar g_u\right)(u_s-\bar u_s)\right\|^2\,\mathrm{d}s\biggr]
\end{align*}
}

and it follows from uniform integrability that $\left\|\left(\hat{y}^{\varepsilon}  - \hat{y},\hat{z}^{\varepsilon} - \hat{z},\hat{r}^{\varepsilon} - \hat{r}\right)\right\|^{2}$ tends to zero as $\varepsilon\downarrow0$. Consequently, the proof is complete.
\end{proof}
 
\begin{lemma}
	Suppose that Assumption~\ref{model} holds. Then, the following variational inequality holds for any admissible control:
	\begin{align}\label{variationalinequality}
		&\mathbb{E} \int_{0}^{T} \bar{\ell}_x 	\hat{x}_t + \bar{\ell}_y \hat{y}_t + \sum_{k=1}^{l} \bar{\ell}_{z_k} \hat{z}^{k}_t + \sum_{i=1}^{d} \bar{\ell}_{r_in(i)} \hat{r}(t,i)n_t(i) + \bar{\ell}_{u}(u_t-\bar u_t)  dt \notag \\
		&\quad + \mathbb{E}\big[ \phi_x(\bar{x}_T)\hat{x}_T \big] + \mathbb{E}\big[ \psi_y(\bar{y}_0)\hat{y}_0 \big] \ge 0,
	\end{align}
	where $\bar{\ell}$ be the short-hand notation defined by
	$\bar{\ell} := \ell(t, \alpha_t, \bar{x}_t, \bar{y}_t, \bar{z}_t, \bar{r}_t n_t, \bar{u}_t)$.
\end{lemma}
\begin{proof}
	For notational convenience, set $\hat y_t^\varepsilon:=(y_t^\varepsilon-\bar y_t)/\varepsilon$, and define $\hat x_t^\varepsilon$, $\hat r_t^\varepsilon$ and $\hat z_t^\varepsilon$ analogously. Since $\bar{u}$ is the optimal control, we have $0\le \varepsilon^{-1}\left[\mathcal{J}(u^{\varepsilon}(\cdot))-\mathcal{J}(\bar{u}(\cdot)) \right]$. Similar to Lemma \ref{variation_estimation}, we obtain the following Taylor expansion
	\begin{align*}
		&\varepsilon^{-1} \left[ \mathcal{J}(u^{\varepsilon}) - \mathcal{J}(\bar{u}) \right] \\
		&= \mathbb{E} \biggl[\int_0^T \int_0^1 \ell_x^\theta \, d\theta\,\hat{x}_t^\varepsilon + \int_{0}^{1} \ell_y^\theta \, d\theta\, \hat{y}_t^\varepsilon +\int_{0}^{1} \ell_{z}^\theta \, d\theta\, \hat{z}_t^{\varepsilon}+ \int_{0}^{1} \ell_u^\theta \, d\theta\, (u_t -\bar{u}_t)  \\
		&\qquad  + \sum_{i=1}^d \int_{0}^{1} \ell_{r_in(i)}^\theta \, d\theta\, \hat{r}_t^{i,\varepsilon} n_t(i) dt\biggr]+\mathbb E\int_0^1 \phi_x(\bar{x}_T+ \theta(x^{\varepsilon}_T-\bar{x}_T) ) \, d\theta\, \hat{x}_T^\varepsilon\\
		&\qquad+\mathbb E\int_0^1 \psi_y(\bar{y}_0+ \theta(y^{\varepsilon}_0-\bar{y}_0) ) \, d\theta\, \hat{y}_0^\varepsilon,
	\end{align*}
where, for any $i\in E_0$, $\left|\mathbb{E}\int_{0}^{T}\left[\int_{0}^{1}\ell_{r_in(i)}^{\theta}\,d\theta\,\, \hat{r}_t^{\varepsilon}(i)-\bar{\ell}_{r_in(i)}\hat{r}(t,i) \right]n_t(i)dt \right|$ is bounded by
\begingroup
\small
\begin{align}\label{varineest}
	& \left|\mathbb{E}\int_{0}^{T}\left[\int_{0}^{1}\ell_{r_in(i)}^{\theta}\,d\theta -\bar{\ell}_{r_in(i)} \right]\hat{r}_t^{\varepsilon}(i)n_t(i)dt \right|+\left|\mathbb{E}\int_{0}^{T} \bar{\ell}_{r_in(i)}\left[\hat{r}_t^{\varepsilon}(i)-\hat{r}(t,i)\right]n_t(i)dt \right|.\nonumber
\end{align}
\endgroup
In light of Lemma~\ref{variation_estimation} and the continuous differentiability and boundedness of $n_t(i)$, it follows that, as $\varepsilon\downarrow0$,
$\ell_{r_in(i)}^{\theta}$ converges to $\bar{\ell}_{r_in(i)}$ and
$\hat{r}_t^{i,\varepsilon}n_t(i)$
converges to $\hat r(t,i)n_t(i)$, both in measure with respect to
$\mathbb{P}\otimes\mathrm{Leb}
\otimes\mathrm{Leb}$. Furthermore, by the linear growth property of $\ell_{r_in(i)}$ and $L^2$ convergences, the integrands on the right-hand sides of \eqref{varineest} are uniformly intgrable with respect to
$\varepsilon$. And we have
$$\lim\limits_{\varepsilon\rightarrow 0+}\mathbb{E}\bigg|\int_{0}^{T}\int_{0}^{1}\ell_{r_in(i)}^{\theta}\,d\theta \hat{r}_t^{i,\varepsilon} n_t(i)-\bar{\ell}_{r_in(i)}\hat{r}(t,i)n_t(i)dt \bigg|=0.$$ Similarly, we have
\begin{align*}
	0&\le \mathbb{E} \int_{0}^{T} \left[ \bar{\ell}_x 	\hat{x}_t + \bar{\ell}_y \hat{y}_t + \sum_{k=1}^{l} \bar{\ell}_{z_k} \hat{z}^{k}_t + \sum_{i=1}^{d} \bar{\ell}_{r_in(i)} \hat{r}^{k}(t,i)n_t(i) + \bar{\ell}_{u} (u_t-\bar{u}_t) \right] \, dt\\
	&+ \mathbb{E}\big[ \phi_x(\bar{x}_T)\hat{x}_T \big] + \mathbb{E}\big[ \psi_y(\bar{y}_0)\hat{y}_0 \big]+o(1).
\end{align*}
Let $\varepsilon$ tend to 0, and we can obtain the conclusion we need.
\end{proof}

Next, we introduce the following adjoint equation, which is a linear coupled FBSDE with Semi-Markovian chain:
\begin{equation}\label{adjoint}
	\left\{
	\begin{aligned}
		\mathrm{d}q_t
		&=
		\bigl(\bar g_y^{\top}q_{t}+\bar\ell_y^{\top}\bigr)\,\mathrm{d}t
		+
		\bigl(\bar g_{z}^{\top}q_{t}
		+\bar\ell_{z}^{\top}\bigr)\,\mathrm{d}B_t
		+\sum_{j=1}^{d}
		\bigl(\bar g_{r_jn(j)}^{\top}(t-)q_{t-}
		+\bar\ell_{r_jn(j)}^{\top}(t-)\bigr)\,
		\mathrm{d}\widetilde V_t^j,\\
		-\mathrm{d}p_t
		&=
		\left[
		\bar f_x^{\top}p_{t}
		+\bar\sigma_x^{\top}\gamma_t
		+\bar g_x^{\top}q_{t}
		+\bar\ell_x^{\top}
		\right]\mathrm{d}t-\gamma_t\,\mathrm{d}B_t
		-\sum_{j=1}^{d}W_t(j)\,\mathrm{d}\widetilde V_t^j,\\
		q_0
		&=\psi_y(\bar y_0)^{\top},\,\, p_T
		=\phi_x(\bar x_T)^{\top}
		+\Upsilon_x(\bar x_T)^{\top}q_T.
	\end{aligned}
	\right.
\end{equation}
where $\bar{g}_{r_jn(j)}^{T}(t-)$ is defined as $\bar{g}_{r_jn(j)}^{T}(t-) = g_{r_jn(j)}^{T}(t, \alpha_{t-}, \bar{x}_{t}, \bar{y}_{t-}, \bar{z}_{t}, \bar{r}_{t}n_t, \bar{u}_t)$ and $\bar{\ell}_{r_jn(j)}^{T}(t-)$ is defined as $\bar{\ell}_{r_jn(j)}^{T}(t-) = \ell_{r_jn(j)}^{T}(t, \alpha_{t-}, \bar{x}_{t}, \bar{y}_{t-}, \bar{z}_{t}, \bar{r}_{t}n_t, \bar{u}_t).$ Combined with the linear growth condition on the partial derivatives of $\ell$, the regularity properties of the solution yield the following integrability condition:
\begin{align*}
	  \big\| \bar{\ell}_{rn}^{-} \big\|_{F_p^2}^{2}\le C_{2,d,T,L,c}\left[1+\|\bar{x}\|_{S^2}^2+\|\bar{y}\|_{D^2}^{2}+\|\bar{z}\|_{L_{p}^2}^{2}+\|\bar{r}\|_{F_p^2}^{2}+\mathbb{E}\int_{0}^{T}\|\bar{u}_t\|^{2}dt\right],
\end{align*}
where $\bar{\ell}_{rn}^{-}(t,i):=\bar{\ell}_{r_in(i)}(t-)$ and $\bar{\ell}_{rn}^{-}\in F_p^2.$
By Assumption~\ref{model}, \eqref{adjoint} satisfies the standard Lipschitz and integrability conditions. Consequently, it follows from \cite{CSW22} and Theorem~\ref{solution} that \eqref{adjoint} admits a unique solution $(q,p,\gamma,W) \in D^{2} \times D^{2} \times L^{2}_{p} \times F^{2}_{p}$.

In what follows, we derive the Hamiltonian system $H:[0,T]\times E_0\times \mathbb{R}^{n}\times \mathbb{R}^{m}\times L(\mathbb{R}^{l};\mathbb{R}^{m})\times L(\mathbb{R}^{d};\mathbb{R}^{m})\times \mathbb{R}^n\times L(\mathbb{R}^{l};\mathbb{R}^{n})\times \mathbb{R}^{m}\times \mathbb{R}^{k}\to \mathbb{R}$ as follows:
\begin{align}\label{Hamiltonian}
	H(t,i, x, y, z, r, p, \gamma, q, u) &=\langle g(t, i, x, y, z, r , u), q \rangle + \langle f(t, i, x, u), p \rangle \nonumber\\
	& + \sum_{k=1}^{l} \langle \sigma^{k}(t, i, x, u), \gamma^{k} \rangle + \ell(t, i, x, y, z, r, u),
\end{align}
where $z=[z^{1},z^{2},\cdots,z^{l}]$, $\gamma=[\gamma^{1},\gamma^{2},\cdots,\gamma^{l}]$ and $r=[r(1), r(2),\cdots,r(d)]$.
Along the optimal trajectory and the adjoint processes, set
\[
\bar H_u(t):=H_u\bigl(
t,\alpha_{t},\bar x_t,\bar y_{t},
\bar z_t,\bar r_tn_t,p_{t},\gamma_t,q_{t-},\bar u_t
\bigr).
\]
 Finally, we present the necessity stochastic maximum principle.

\begin{theorem}[Necessary stochastic maximum principle]
	\label{thm:maximum_principle}
	Under the standing assumptions, let $\bar u\in\mathcal U_{\rm ad}$
	minimize \eqref{indexfunctional}, and let $(q,p,\gamma,W)$ solve
	\eqref{adjoint}. Then
	\begin{equation}\label{eq:maximum_principle}
		\langle \bar H_u(t), v-\bar u_t\rangle\ge0,
		\qquad\text{for every }v\in U,
	\end{equation}
	for $( Leb\otimes\mathbb P)$-almost every $(t,\omega)$.
\end{theorem}
\begin{proof} 
Applying integration by parts to
$\langle p_t,\hat x_t\rangle$ and $\langle q_t,\hat y_t\rangle$, using $\hat x_0=0$,
and taking expectations, we obtain
\begin{align}\label{variationalinequality2}
	\mathbb E\bigl[\phi_x(\bar x_T)\hat x_T\bigr]
	+&\mathbb E\bigl[\psi_y(\bar y_0)\hat y_0\bigr]=
	\mathbb E\int_0^T
	\biggl[
	-\langle\bar\ell_x^{\top},\hat x_t\rangle
	-\langle\bar\ell_y^{\top},\hat y_t\rangle
	-\langle\bar\ell_{z}^{\top},\hat z_t\rangle+\langle\bar\sigma_u^{\top}\gamma_t,\, u_t - \bar{u}_t\rangle\nonumber\\
	&-\sum_{j=1}^{d}
	\langle\bar\ell_{\bar{r}_jn(j)}^{\top},\hat r_t(j)\rangle n_t(j)+\langle \bar f_u^{\top}p_t,\, u_t - \bar{u}_t\rangle +\langle \bar g_u^{\top}q_{t-},\, u_t - \bar{u}_t\rangle\biggr]\mathrm dt.
\end{align}
 Especially, let $u=v1_{A\times [t_0,t_0+\delta)}+\bar{u}1_{{A\times [t_0,t_0+\delta)}^{C}},$ where $v\in U$, $t_0\in[0,T]$ and $A\in\mathscr{F}_{t_0}$. 
Substituting \eqref{variationalinequality2} into \eqref{variationalinequality}, yields
\begin{align*}
	&\mathbb{E} \bigg[ 1_{A} \frac{1}{\delta} \int_{t_0}^{t_0+\delta}  \langle g^{T}_u(t, \alpha_t, \bar{x}_t, \bar{y}_t, \bar{z}_t, \bar{r}_t n_t, \bar{u}_t)q_{t-}, v - \bar{u}_t \rangle + \langle f^{T}_u(t, \alpha_t, \bar{x}_t, \bar{u}_t)p_t, v - \bar{u}_t \rangle \\
	&\quad + \langle \bar{\sigma}_u^{T}(t, \alpha_t, \bar{x}_t, \bar{u}_t)\gamma_t, v - \bar{u}_t \rangle + \langle \ell_u^{T}(t, \alpha_t, \bar{x}_t, \bar{y}_t, \bar{z}_t, \bar{r}_t n_t, \bar{u}_t), v - \bar{u}_t \rangle \, dt \bigg] \ge 0.
\end{align*}
Letting \(\delta\downarrow0\), we obtain \(\mathbb E\bigl[\mathbf 1_A\langle\bar H_u(t),v-\bar u_t\rangle\bigr]\ge0\) for Lebesgue-almost every \(t\in[0,T]\) and every \(A\in\mathscr F_t\). This leads to $\langle \bar H_u(t_0), v-\bar u_{t_0}\rangle \ge 0$ for every $v\in U$, for $( Leb\otimes\mathbb P)$-almost every $(t,\omega)\in [0,T]\times \Omega$.
\end{proof}

\subsection{Applications in LQ control problems}
We illustrate the stochastic maximum principle through a linear quadratic (LQ) control problem with Markov-chain switching. This class of problems is widely used in control theory and has a tractable structure. Here we consider the linear forward--backward stochastic system
\begin{equation}\label{eq:lq-system}
	\left\{
	\begin{aligned}
		\mathrm{d}x_t
		&=\bigl(A(\alpha_t)x_t+B(\alpha_t)u_t\bigr)\,\mathrm{d}t
		+\bigl(C(\alpha_t)x_t+D(\alpha_t)u_t\bigr)\,\mathrm{d}B_t,\\
		-\mathrm{d}y_t
		&=\bigl(E(\alpha_t)x_t+F(\alpha_t)y_t+G(\alpha_t)z_t
		+\sum_{j\in E_0}I^{j}(\alpha_t)r_t(j)n_t(j)+K(\alpha_t)u_t\bigr)\,\mathrm{d}t\\
		&\quad-z_t\,\mathrm{d}B_t
		-\sum_{j\in E_0}r_t(j)\,\mathrm{d}\widetilde{V}_t^{j},\\
		 x_0&=x,\quad y_T=\Upsilon(\alpha_T)x_T.
	\end{aligned}
	\right.
\end{equation}
The associated quadratic cost is
\begingroup
\setlength{\jot}{0pt}
\small
\begin{equation}
	\begin{aligned}
		\mathcal J(u)=&\frac{1}{2}\mathbb{E}\int_0^T
		\bigg[\langle x_t,\, L(\alpha_t)x_t\rangle 
		+\langle y_t,\, M(\alpha_t)y_t\rangle  +\langle z_t,\, N(\alpha_t)z_t\rangle +\langle u_t,\, Q(\alpha_t)u_t \rangle \notag \\
		&+\sum_{j\in E_0}n_t^2(j)\langle r_t(j),\, P^j(\alpha_t)r_t(j) \rangle \bigg]\mathrm{d}t+\frac{1}{2}\mathbb{E}[\langle x_T,\,R(\alpha_T)x_T \rangle] +\frac{1}{2}\mathbb{E}[\langle y_0,\, S(\alpha_0)y_0\rangle].
	\end{aligned}
\end{equation}
\endgroup
 All coefficients are deterministic measurable functions of the regime. For each \(j\in E_0\), assume that \(L(j),M(j),N^{k}(j),P(j),R(j),S(j)\) are non-negative symmetric matrices and \(Q(j)>\delta I \) for some $\delta >0$, where $I$ is identity matrix and is different from $I^{j}(k)$. We seek to minimize $\mathcal J(u)$ over the admissible control class \(\mathcal U_{ad}\), with control domain \(U=\mathbb R^k\). Let \(u\) be an optimal control with corresponding trajectory \((x,y,z,r)\). For \(u^{\varepsilon}=\varepsilon u+(1-\varepsilon)v\) with some \(v\in\mathcal{U}_{ad}\), let \((x^{\varepsilon},y^{\varepsilon},z^{\varepsilon},r^{\varepsilon})\) be the corresponding trajectory. Denote \(\hat{x}=\frac{x^{\varepsilon}-x}{\varepsilon}\), and define \((\hat{y},\hat{z},\hat{r})\) similarly and $(\hat{x},\hat{y},\hat{z},\hat{r})$ is the solution of the linear FBSDE
\begin{equation}\label{eq:lq-variation}
	\left\{
	\begin{aligned}
		\mathrm{d}\hat x_t
		&=\bigl(A(\alpha_t)\hat x_t+B(\alpha_t)(v_t-u_t)\bigr)\,\mathrm{d}t
		+\bigl(C(\alpha_t)\hat x_t+D(\alpha_t)(v_t-u_t)\bigr)\,\mathrm{d}B_t,\\
		-\mathrm{d}\hat y_t
		&=\bigl(E(\alpha_t)\hat x_t+F(\alpha_t)\hat y_t+G(\alpha_t)\hat z_t
		+\sum_{j\in E_0}I^{j}(\alpha_t)\hat r_t(j)n_t(j)\\
		&\qquad\qquad+K(\alpha_t)(v_t-u_t)\bigr)\,\mathrm{d}t-\hat z_t\,\mathrm{d}B_t
		-\sum_{j\in E_0}\hat r_t(j)\,\mathrm{d}\widetilde{V}_t^{j},\\
		\hat x_0&=0,\quad \hat y_T=\Upsilon(\alpha_T)\hat x_T.
	\end{aligned}
	\right.
\end{equation}
The adjoint equation is a linear FBSDE with semi-Markov jumps:
\begingroup
\begin{equation}\label{eq:lq-adjoint}
	\left\{
	\begin{aligned}
		-dp_t &= A(\alpha_t)^{\top}p_t + E(\alpha_t)^{\top}q_t + C(\alpha_t)^{\top}\gamma_t + L(\alpha_t)x_t\,\mathrm{d}t  \\
        &- \gamma_t\,\mathrm{d}B_t - \sum_{j \in E_0} W_t(j)\,\mathrm{d}\widetilde{V}_t^j, \\
		dq_t &= \left[F(\alpha_t)^{\top}q_t + M(\alpha_t)y_t\right]\,\mathrm{d}t  + \left[G(\alpha_t)^{\top}q_t + N(\alpha_t)z_t\right]\,\mathrm{d}B_t \\
		& + \sum_{j\in E_0}\left[I^{j}(\alpha_{t-})^{\top}q_{t-} + P^{j}(\alpha_{t-})r_t(j) n_{t}(j)\right]\,\mathrm{d}\widetilde{V}_t^{j}, \\
		p_T &= \Upsilon(\alpha_T)^{\top}q_T + R(\alpha_T)x_T, \quad q_0 = S(\alpha_0)y_0.
	\end{aligned}
	\right.
\end{equation}
\endgroup
If $u_t=-Q(\alpha_{t-})^{-1}\left[K^{\top}(\alpha_{t-})q_{t-}+B(\alpha_{t-})^{\top}p_{t-}+\sum_{k=1}^{l}D^{k}(\alpha_{t-}^{\top})\gamma_t^k\right],$ the optimal control $u$ satisfies $\mathbb{E} \int_{0}^{T} \big\langle K^{\top}(\alpha_t)q_{t-}+B(\alpha_t)^{\top}p_{t-}+\sum_{k=1}^{l}D^{k}(\alpha_t)^{\top}\gamma_t^k+Q(\alpha_t)u_t,\, v \big\rangle\mathrm{d}t = 0$ for any $v\in \mathbb{R}^{k}.$ Together this with integration by parts yielding that
\begin{align*}
	&\frac{1}{\varepsilon} (\mathcal J(u^{\varepsilon})-\mathcal J(u))\\
    &= \frac{\varepsilon}{2} \mathbb{E} \Bigg[ \langle \hat{x}_T, R(\alpha_T)\hat{x}_T \rangle + \langle \hat{y}_0, S(\alpha_0)\hat{y}_0 \rangle + \int_0^T \langle \hat{x}_t, L(\alpha_t)\hat{x}_t \rangle + \langle \hat{y}_t, M(\alpha_t)\hat{y}_t \rangle  \\
	& +  \langle \hat{z}_t, N(\alpha_t)\hat{z}_t \rangle+ \sum_{j \in E_0} n^2_t(j) \langle \hat{r}_t(j), P^j(\alpha_t)\hat{r}_t(j) \rangle + \langle v_t-u_t,\, Q(\alpha_t)(v_t-u_t)\rangle\,\mathrm{d} t \Bigg]\ge 0
\end{align*}
and $u$ is an optimal control.

The LQ example highlights how the semi-Markov transition
mechanism enters the adjoint system. If the semi-Markov process is constructed from a Poisson random measure as in \cite{D14} and the control problem is posed under the filtration generated by Poisson random measure and the Brownian motion, then the BSDEs contain no semi-Markov jump terms and the semi-Markov switching enters the dynamics of the adjoint BSDE explicitly only through its drift term. In contrast to the adjoint equation \eqref{eq:lq-adjoint} derived within our framework, the jump terms are instead expressed directly in terms of the compensated counting processes $\widetilde V^j$. This representation makes more
effect of Semi-Markov process on the adjoint dynamics explicit and characterizes an optimal control using only the information generated by the Brownian motion and the semi-Markov process.

\appendix
\section{Proof of Theorem \ref{solution}}\textit{Step 1.} We first consider the solution of the following BSDE:
	\begin{align}\label{bsde0}
		Y_t^{0}=\xi +\int_{t}^{T} g(s,0,0,0)ds-\int_{t}^{T}q^{0}_sdB_s-\sum_{i=1}^{d}\int_{t}^{T}r^{0}_s(i)d\widetilde{V}_s(i).
	\end{align}
	 Let \(Y^0\) denote a c\`adl\`ag modification of the process
	\(\bigl\{\mathbb E[\xi+\int_t^T g(s,0,0,0)\,\mathrm ds
	\mid\mathscr F_t]\bigr\}_{0\le t\le T}\), which belongs to $D^2[t_0,T]$
	by Doob's inequality and integrability of $g$. 
	
	\textit{Step 2.} Next, for each $n\ge 1$, we consider the BSDE of the form:
	\begin{align}\label{bsden}
		Y_t^{n}=\xi +\int_{t}^{T} g(s,Y_s^{n-1},q_s^{n-1},r^{n-1}_s)ds-\int_{t}^{T}q^{n}_sdB_s-\sum_{i=1}^{d}\int_{(t,T]}r^{n}(s,i)d\widetilde{V}_s^{i}.
	\end{align}
	By an argument analogous to that in Step 1, there exists a solution $(Y^{n}, q^n, r^n) \in D^2 \times L_{p}^2 \times F_{p}^2$ to \eqref{bsden}. We denote this solution by $(Y^{n}, q^n, r^n) = \Lambda(Y^{n-1}, q^{n-1}, r^{n-1})$. We then prove that $\Lambda$ is a contraction on $D^2 \times L_{p}^2 \times F_{p}^2$. For notational simplicity, we denote $r(s,\cdot)$ as $r_s$.
	
	Applying the It\^o's formula to $\|Y_t^{n+1}-Y_t^{n}\|^2$ yields
    \begingroup
    \setlength{\jot}{0pt}
	\begin{align}\label{ito}
		- \big\|Y_t^{n+1} - Y_t^n\big\|^2
		&= -2\int_t^T \Big\langle Y_s^{n+1} - Y_s^n,\;
		g\big(s,Y_s^n,q_s^n,r_s^n\big) - g\big(s,Y_s^{n-1},q_s^{n-1},r_s^{n-1}\big)
		\Big\rangle ds\nonumber \\
		&\quad + 2\int_t^T \big\langle Y_s^{n+1}-Y_s^n,\; q_s^{n+1}-q_s^n \big\rangle dB_s
		+ \int_t^T \big\|q_s^{n+1}-q_s^n\big\|^2 ds\nonumber \\
		&\quad + \sum_{i=1}^{d}\int_t^T\big\|r^{n+1}(s,i) - r^n(s,i)\big\|^2 n_s(i)ds\nonumber \\
		&\quad + \sum_{i=1}^{d}\int_{(t,T]} 2\Big\langle r^{n+1}(s,i)-r^n(s,i),\; Y_{s-}^{n+1}-Y_{s-}^n \Big\rangle d\widetilde{V}^{i}_s\nonumber \\
		&\quad + \sum_{i=1}^{d}\int_{(t,T]} \|r^{n+1}(s,i)-r^n(s,i)\|^2 d\widetilde{V}_s^{i}.
	\end{align}
    \endgroup
	By \eqref{ito}, Young's inequality and (H2), we have
	\begin{align}\label{contraction1}
		&\sup_{t_0\le s\le T}\mathbb{E}\big\|Y_s^{n+1}-Y_s^n\big\|^2
		+\big\|q^{n+1}-q^{n}\big\|^2_{L^{2}_p[t_0,T]} +
		\big\|r^{n+1}-r^{n}\big\|^2 _{F^{2}_p[t_0,T]}\nonumber \\
		&\le 4\mathbb{E}\int_{t_0}^T \left| \Big\langle Y_s^{n+1} - Y_s^n,\;
		g\big(s,Y_s^n,q_s^n,r_s^n\big) - g\big(s,Y_s^{n-1},q_s^{n-1},r_s^{n-1}\big)
		\Big\rangle \right| ds\nonumber \\  
		&\le\,\frac{L(T-t_0)}{\varepsilon}\sup_{t_0\le s\le T}\mathbb{E}\big\|Y_s^{n+1}-Y_s^n\big\|^2
		+12\varepsilon L(T-t_0)\big\|Y_s^{n}-Y_s^{n-1}\big\|_{D^2[t_0,T]}^2\nonumber \\
		&+12\varepsilon L\left[
		 \big\|q^{n}-q^{n-1}\big\|^2_{L^{2}_p[t_0,T]} +
		 \big\|r^{n}-r^{n-1}\big\|^2 _{F^{2}_p[t_0,T]}
		\right],
	\end{align}
	which leads to the left-hand side of \eqref{contraction1} is bounded by $$\frac{12\varepsilon L}{1 - \frac{L(T - t_0)}{\varepsilon}} \left[(T-t_0)\sup_{t_0 \le s \le T} \mathbb{E}\|Y_s^n - Y_s^{n-1}\|^2+\big\|(q^{n}-q^{n-1},r^{n}-r^{n-1})\big\|^2_{[t_0,T]} \right],$$
	where $t_0$ and $\varepsilon$ will be given latter.
	
	Taking the supremum first and then the expectation in \eqref{ito}, together with BDG's inequality, yields
	\begin{align}
		\|Y^{n+1}-Y^n\|&_{D^2[t_0,T]}^2\le  2C_2\mathbb{E}\bigg[ \int_{t_0}^{T}|\langle Y_s^{n+1}-Y_s^n,\; q_s^{n+1}-q_s^n \rangle |^2 ds  \bigg]^{\frac{1}{2}}\nonumber\\
		&+ 2\mathbb{E}\int_{t_0}^T \left| \left\langle Y_s^{n+1} - Y_s^n,\;
		g(s,Y_s^n,q_s^n,r_s^n) - g(s,Y_s^{n-1},q_s^{n-1},r_s^{n-1})
		\right\rangle \right|ds \nonumber \\
		& + 2\mathbb{E}\sup_{t_0\le t\le T}
		\left| \sum_{i=1}^{d}\int_{(t_0,t]} \langle r^{n+1}(s,i)-r^n(s,i),\;
		Y_{s-}^{n+1}-Y_{s-}^n \rangle d\widetilde{V}_s^{i} \right|\nonumber \\
		& + \mathbb{E}\sup_{t_0\le t\le T}
		\left|\sum_{i=1}^{d} \int_{(t_0,t]} \|r^{n+1}(s,i)-r^n(s,i)\|^2  d\widetilde{V}_s^{i} \right|,\label{esup_est_1}
	\end{align}
	where the last term in the right-hands side of the inequality is bounded by $2\|r^{n+1}-r^{n}\|^2_{F^2_p[t_0,T]}$ and $2\mathbb{E}\sum_{i=1}^{d}
		 \int_{t_0}^T\left|\langle r^{n+1}(s,i)-r^n(s,i),\;
		Y_{s-}^{n+1}-Y_{s-}^n \rangle \right|n_s(i)ds.$ Combing these with Young's inequality leads to
	\begin{align*}
		&(1-\varepsilon_1)\|Y^{n+1}-Y^n\|_{D^2[t_0,T]}^2 \nonumber\\ 
		&\le \frac{C_2^{2}}{\varepsilon_1} \big\|q^{n+1}-q^{n}\big\|^2_{L^{2}_p[t_0,T]}+ \left(\frac{L(T-t_0)}{\varepsilon}+2(T-t_0) \right)\sup_{t_0 \le s \le T}\mathbb{E}\|Y_s^{n+1}-Y_s^{n}\|^{2}\nonumber\\
		&+(2+2c)\|r^{n+1}-r^n\|^{2}_{F_p^{2}[t_0,T]}+3\varepsilon L(T-t_0)\mathbb{E}\left[\sup_{t_0\le t\le T}\|Y_t^{n}-Y_t^{n-1}\|^{2}\right]\nonumber\\
		&+3\varepsilon L\left(\|q^n-q^{n-1}\|^{2}_{L^{2}_p[t_0,T]}+\|r^{n}-r^{n-1}\|^{2}_{F_{p}^{2}} \right).
	\end{align*}
	Combing this with \eqref{contraction1} gain 
	\begin{align}\label{contraction2}
		\|Y^{n+1}-Y^{n}\|_{D^{2}[t_0,T]}^2\le
		\frac{C_0}{1-\varepsilon_1} \|(Y^{n}-Y^{n-1}, q^{n}-q^{n-1},r^{n}-r^{n-1} )\|_{[t_0,T]}^2,
	\end{align}
	where $C_0 :=\frac{12\varepsilon L}{1-\frac{L(T-t_0)}{\varepsilon}}\left[\left(\frac{L}{\varepsilon}+3 \right)(T-t_0)+\frac{C_2^2}{\varepsilon_1}+3+2cd\right]$ and there exist appropriate $\varepsilon , \varepsilon_1 \in (0,1)$ and $t_0 \in (0,T)$ such that $C_0 < 1-\varepsilon_1$.
	Together this with \eqref{contraction1}, $\Lambda$ is a contraction on the space $D^2 \times L_{p}^2 \times F_{p}^2$ over $[t_0,T]$, and hence \eqref{functionbsde} admits a unique solution on $[t_0,T]$. Consequently, the \eqref{functionbsde} has a unique solution on $[0,T]$.
	
	\textit{Step 3.} Finally, we give the estimate for the solution of the BSDE.For $k=1, 2$ and $(Y, Z, r)\in D^2 \times L_{p}^2 \times F_{p}^2$, we define $(\tilde{Y}, \tilde{Z}, \tilde{r})=\Lambda^k(Y, Z, r)$ as the solution to the following BSDE:
	\[\tilde{Y}_t=\xi^{k} +\int_{t}^{T} g^{k}(s,Y_s,Z_s,r_s)ds-\int_{t}^{T}\tilde{q}_sdB_s-\sum_{i=1}^{d}\int_{t}^{T}\tilde{r}^{k}_s(i)d\widetilde{V}_s(i).
	\] By Step 2, $\Lambda^k$ is a contraction mapping on $D^2 \times L_{p}^2 \times F_{p}^2$. Denoting $(Y^k, Z^k, r^k)$ as the solution to \eqref{bsdek}, we have the following estimate:
	\begin{align}\label{bsdeesti}
		\|(Y^1, Z^1, r^1)-(Y^2, Z^2, r^2)\|\le \frac{1}{1-\|\Lambda_1\|_{op}}\|\Lambda^{1}(Y^2, Z^2, r^2)-\Lambda^{2}(Y^2, Z^2, r^2)\|,
	\end{align}
	where $\Lambda^{1}(Y^2, Z^2, r^2)-\Lambda^{2}(Y^2, Z^2, r^2)$ is the solution of the following BSDE:
	\begin{align*}
		Y_t&=\xi^{1}-\xi^{2} +\int_{t}^{T} g^{1}(s,Y^{2}_s,Z^{2}_s,r^{2}_s(\cdot))-g^{2}(s,Y^{2}_s,Z^{2}_s,r_s^{2}(\cdot))ds\\
        &-\int_{t}^{T}q_sdB_s-\sum_{i=1}^{d}\int_{(t,T]}r_s(i)d\widetilde{V}_s(i).   
	\end{align*}
	Applying \eqref{bsdeesti} and employing a derivation analogous to Step 1, we arrive at: 
    \begingroup
    \small
	\begin{align*}
		&\|(Y^1, Z^1, r^1)-(Y^2, Z^2, r^2)\|^{2}\\
		&\le C_3\bigg[\mathbb{E}\|\xi_1-\xi_2\|^{2}+\mathbb{E}\bigg[\int_{0}^{T}\left\|g^{1}(s,Y^{2}_s,Z^{2}_s,r^{2}(s,\cdot))-g^{2}(s,Y^{2}_s,Z^{2}_s,r^{2}(s,\cdot)) \right\|ds\bigg]^{2} \bigg],
	\end{align*}
    \endgroup
	where $C_3=\frac{C_2}{(1-\|\Lambda_1\|)^{2}}$.
\nocite{*}
\bibliographystyle{abbrvnat}
\bibliography{references}

@article{ZY03,
  author  = {Zhou, X. Y. and Yin, G.},
  title   = {{Markowitz}'s mean-variance portfolio selection with
             regime switching: A continuous-time model},
  journal = {SIAM J. Control Optim.},
  volume  = {42},
  year    = {2003},
  pages   = {1466--1482}
}

@book{EAM94,
  author    = {Elliott, R. J. and Aggoun, L. and Moore, J. B.},
  title     = {Hidden Markov Models: Estimation and Control},
  series    = {Appl. Math. (N.Y.)},
  volume    = {29},
  publisher = {Springer},
  address   = {New York},
  year      = {1995}
}

@article{DH12,
  author  = {Donnelly, C. and Heunis, A. J.},
  title   = {Quadratic risk minimization in a regime-switching model
             with portfolio constraints},
  journal = {SIAM J. Control Optim.},
  volume  = {50},
  year    = {2012},
  pages   = {2431--2461}
}

@article{CSW22,
  author  = {Chen, T. and Song, Y. and Wu, Z.},
  title   = {The maximum principle for stochastic control problem
             with {Markov} chain in progressive structure},
  journal = {Systems Control Lett.},
  volume  = {166},
  year    = {2022},
  eid     = {105303}
}

@article{GG09,
  author  = {Ghosh, M. K. and Goswami, A.},
  title   = {Risk minimizing option pricing in a {semi-Markov}
             modulated market},
  journal = {SIAM J. Control Optim.},
  volume  = {48},
  year    = {2009},
  pages   = {1519--1541}
}

@article{D14,
  author  = {Deshpande, A.},
  title   = {Sufficient stochastic maximum principle for the optimal
             control of {semi-Markov} modulated jump-diffusion with
             application to financial optimization},
  journal = {Stoch. Anal. Appl.},
  volume  = {32},
  year    = {2014},
  pages   = {911--933}
}

@article{E20,
  author  = {Elliott, R. J.},
  title   = {The semimartingale dynamics and generator of a continuous
             time {semi-Markov} chain},
  journal = {J. Stoch. Anal.},
  volume  = {1},
  number  = {1},
  year    = {2020},
  eid     = {1}
}

@article{GSY24,
  author  = {Goswami, A. and Saha, S. and Yadav, R. K.},
  title   = {Semimartingale representation of a class of
             {semi-Markov} dynamics},
  journal = {J. Theoret. Probab.},
  volume  = {37},
  year    = {2024},
  pages   = {489--510}
}

@article{SE26,
  author  = {Siu, T. K. and Elliott, R. J.},
  title   = {A martingale representation for a {European}-style option
             under a {semi-Markov}-switching diffusion model},
  journal = {Front. Math. Finance},
  volume  = {10},
  year    = {2026},
  pages   = {77--98}
}

@article{FP15,
  author  = {Fodra, P. and Pham, H.},
  title   = {High frequency trading and asymptotics for small risk aversion
             in a {Markov} renewal model},
  journal = {SIAM J. Financial Math.},
  volume  = {6},
  year    = {2015},
  pages   = {656--684}
}

@article{HSZ14,
  author  = {Huang, J. and Shi, Y. and Zhang, X.},
  title   = {Active fault tolerant control systems by the
             {semi-Markov} model approach},
  journal = {Internat. J. Adapt. Control Signal Process.},
  volume  = {28},
  year    = {2014},
  pages   = {833--847}
}

@article{KSU10,
  author  = {Kharoufeh, J. P. and Solo, C. J. and Ulukus, M. Y.},
  title   = {{Semi-Markov} models for degradation-based reliability},
  journal = {IIE Trans.},
  volume  = {42},
  year    = {2010},
  pages   = {599--612}
}

@article{MLD14,
  author  = {Malefaki, S. and Limnios, N. and Dersin, P.},
  title   = {Reliability of maintained systems under a {semi-Markov}
             setting},
  journal = {Reliab. Eng. Syst. Saf.},
  volume  = {131},
  year    = {2014},
  pages   = {282--290}
}

@book{G15,
  author    = {Grabski, F.},
  title     = {Semi-Markov Processes: Applications in System
               Reliability and Maintenance},
  publisher = {Elsevier},
  address   = {Amsterdam},
  year      = {2015}
}

@book{LO01,
  author    = {Limnios, N. and Opri{\c{s}}an, G.},
  title     = {Semi-Markov Processes and Reliability},
  publisher = {Birkh{\"a}user},
  address   = {Boston},
  year      = {2001}
}

@article{SBNG03,
  author  = {Shi, P. and Boukas, E.-K. and Nguang, S. K.
             and Guo, X.},
  title   = {Robust disturbance attenuation for discrete-time active
             fault tolerant control systems with uncertainties},
  journal = {Optim. Control Appl. Methods},
  volume  = {24},
  year    = {2003},
  pages   = {85--101}
}

@article{WM19,
  author  = {Wu, X. and Mu, X.},
  title   = {Event-triggered control for networked nonlinear
             {semi-Markovian} jump systems with randomly occurring
             uncertainties and transmission delay},
  journal = {Inform. Sci.},
  volume  = {487},
  year    = {2019},
  pages   = {84--96}
}

@article{DE92,
  author  = {Duffie, D. and Epstein, L. G.},
  title   = {Stochastic differential utility},
  journal = {Econometrica},
  volume  = {60},
  year    = {1992},
  pages   = {353--394}
}

@article{EPQ97,
  author  = {El Karoui, N. and Peng, S. and Quenez, M.-C.},
  title   = {Backward stochastic differential equations in finance},
  journal = {Math. Finance},
  volume  = {7},
  year    = {1997},
  pages   = {1--71}
}

@article{P90,
  author  = {Peng, S.},
  title   = {A general stochastic maximum principle for optimal
             control problems},
  journal = {SIAM J. Control Optim.},
  volume  = {28},
  year    = {1990},
  pages   = {966--979}
}

@article{P93,
  author  = {Peng, S.},
  title   = {Backward stochastic differential equations and
             applications to optimal control},
  journal = {Appl. Math. Optim.},
  volume  = {27},
  year    = {1993},
  pages   = {125--144}
}

@article{Y10,
  author  = {Yong, J.},
  title   = {Optimality variational principle for controlled
             forward-backward stochastic differential equations
             with mixed initial-terminal conditions},
  journal = {SIAM J. Control Optim.},
  volume  = {48},
  year    = {2010},
  pages   = {4119--4156}
}

@article{HJX18,
  author  = {Hu, M. and Ji, S. and Xue, X.},
  title   = {A global stochastic maximum principle for fully coupled
             forward-backward stochastic systems},
  journal = {SIAM J. Control Optim.},
  volume  = {56},
  year    = {2018},
  pages   = {4309--4335}
}

@article{D11,
  author  = {Donnelly, C.},
  title   = {Sufficient stochastic maximum principle in a
             regime-switching diffusion model},
  journal = {Appl. Math. Optim.},
  volume  = {64},
  year    = {2011},
  pages   = {155--169}
}

@article{TW12,
  author  = {Tao, R. and Wu, Z.},
  title   = {Maximum principle for optimal control problems of
             forward-backward regime-switching system and applications},
  journal = {Systems Control Lett.},
  volume  = {61},
  year    = {2012},
  pages   = {911--917}
}

@article{MP17,
  author  = {Menoukeu Pamen, O.},
  title   = {Maximum principles of {Markov} regime-switching
             forward-backward stochastic differential equations
             with jumps and partial information},
  journal = {J. Optim. Theory Appl.},
  volume  = {175},
  year    = {2017},
  pages   = {373--410}
}

@incollection{M72,
  author    = {Meyer, P.-A.},
  title     = {Temps d'arr{\^e}t alg{\'e}briquement pr{\'e}visibles},
  booktitle = {S{\'e}minaire de Probabilit{\'e}s VI},
  series    = {Lecture Notes in Math.},
  volume    = {258},
  publisher = {Springer},
  address   = {Berlin},
  year      = {1972},
  pages     = {159--163}
}

@article{KT65,
  author  = {Korolyuk, V. S. and Tomusyak, A. A.},
  title   = {Description of the functioning of systems with reserves
             by means of {semi-Markov} processes},
  journal = {Cybernetics},
  volume  = {1},
  year    = {1965},
  pages   = {58--63}
}

@book{AB06,
  author    = {Aliprantis, C. D. and Border, K. C.},
  title     = {Infinite Dimensional Analysis: A Hitchhiker's Guide},
  edition   = {3rd},
  publisher = {Springer},
  address   = {Berlin},
  year      = {2006}
}

@article{C69,
  author  = {{\c{C}}{\i}nlar, E.},
  title   = {{Markov} renewal theory},
  journal = {Adv. in Appl. Probab.},
  volume  = {1},
  year    = {1969},
  pages   = {123--187}
}

@book{BSW14,
  author    = {B{\"o}ttcher, B. and Schilling, R. L. and Wang, J.},
  title     = {L{\'e}vy Matters III: L{\'e}vy-Type Processes:
               Construction, Approximation and Sample Path Properties},
  series    = {Lecture Notes in Math.},
  volume    = {2099},
  publisher = {Springer},
  address   = {Cham},
  year      = {2014}
}

@book{RY99,
  author    = {Revuz, D. and Yor, M.},
  title     = {Continuous Martingales and Brownian Motion},
  edition   = {3rd},
  series    = {Grundlehren Math. Wiss.},
  volume    = {293},
  publisher = {Springer},
  address   = {Berlin},
  year      = {1999}
}

@book{C11,
  author    = {{\c{C}}{\i}nlar, E.},
  title     = {Probability and Stochastics},
  series    = {Grad. Texts in Math.},
  volume    = {261},
  publisher = {Springer},
  address   = {New York},
  year      = {2011}
}

@book{GF16,
  author    = {Le Gall, J.-F.},
  title     = {Brownian Motion, Martingales, and Stochastic Calculus},
  series    = {Grad. Texts in Math.},
  volume    = {274},
  publisher = {Springer},
  address   = {Cham},
  year      = {2016}
}

@book{HWY92,
  author    = {He, S.-W. and Wang, J.-G. and Yan, J.-A.},
  title     = {Semimartingale Theory and Stochastic Calculus},
  publisher = {Science Press and CRC Press},
  address   = {Beijing and Boca Raton, FL},
  year      = {1992}
}

@article{D76,
  author  = {Davis, M. H. A.},
  title   = {The representation of martingales of jump processes},
  journal = {SIAM J. Control Optim.},
  volume  = {14},
  year    = {1976},
  pages   = {623--638}
}

@article{J75,
  author  = {Jacod, J.},
  title   = {Multivariate point processes: Predictable projection,
             {Radon--Nikodym} derivatives, representation of martingales},
  journal = {Z. Wahrscheinlichkeitstheorie verw. Gebiete},
  volume  = {31},
  year    = {1975},
  pages   = {235--253}
}

@article{DT22,
  author  = {Di Tella, P.},
  title   = {On the propagation of the weak representation property
             in independently enlarged filtrations: The general case},
  journal = {J. Theoret. Probab.},
  volume  = {35},
  year    = {2022},
  pages   = {2194--2216}
}

@article{CM08,
  author  = {Cr{\'e}pey, S. and Matoussi, A.},
  title   = {Reflected and doubly reflected {BSDEs} with jumps:
             A priori estimates and comparison},
  journal = {Ann. Appl. Probab.},
  volume  = {18},
  year    = {2008},
  pages   = {2041--2069}
}

@book{YZ99,
  author    = {Yong, J. and Zhou, X. Y.},
  title     = {Stochastic Controls: Hamiltonian Systems and {HJB} Equations},
  series    = {Appl. Math. (N.Y.)},
  volume    = {43},
  publisher = {Springer},
  address   = {New York},
  year      = {1999}
}

@book{Z18,
  author    = {Zhang, J.},
  title     = {Backward Stochastic Differential Equations:
               From Linear to Fully Nonlinear Theory},
  series    = {Probab. Theory Stoch. Model.},
  volume    = {86},
  publisher = {Springer},
  address   = {New York},
  year      = {2017}
}
\end{document}